\documentclass{article}
\usepackage{fullpage}
\usepackage{graphicx} 
\usepackage{amsfonts}
\usepackage{amsthm}
\usepackage{thmtools}
\usepackage{amsmath}
\usepackage{amssymb}
\usepackage{mathabx}
\usepackage{mathrsfs}
\usepackage{mathptmx}
\usepackage{comment}
\usepackage{dsfont}
\usepackage{bm}
\usepackage{xcolor}
\usepackage{enumitem}
\usepackage[
backend=biber,
style=alphabetic,
sorting=nyt,
doi=false,
url=false,
isbn=false
]{biblatex}
\usepackage{titling}
\usepackage{hyperref}
\usepackage{cleveref}
\usepackage{setspace}
\usepackage{permuton_macros}
\usepackage{tikz}
\usetikzlibrary{decorations.pathreplacing}
\usepackage{xcolor}
\usepackage{graphicx}
\usepackage{caption}
\definecolor{colorI1}{RGB}{230, 97, 1}
\definecolor{colorI2}{RGB}{253, 184, 99}
\definecolor{colorI3}{RGB}{178, 171, 210}
\definecolor{colorI4}{RGB}{94, 60, 153}
\definecolor{colorI5}{RGB}{27, 120, 55}
\definecolor{colorI6}{RGB}{166, 219, 160}
\definecolor{dietred}{RGB}{178, 24, 43}
\definecolor{panelbg}{RGB}{251, 250, 248}
\definecolor{framecol}{RGB}{45, 52, 60}
\definecolor{rulecol}{RGB}{75, 85, 98}

\newcommand{\drawdietpanel}[3]{%
  \begin{scope}[shift={(#1,#2)}]
    \fill[panelbg] (0,0) rectangle (50,50);
    \foreach \x/\y in {#3} {
      \fill[dietred] (\x-1, \y-1) rectangle (\x, \y);
    }
    \draw[framecol, line width=0.7pt] (0,0) rectangle (50,50);
  \end{scope}
}

\title{The permutation limit of random discrete interval exchange transformations}
\author{Dávid Foris\thanks{ELTE Eötvös Loránd University, Pázmány Péter Sétány 1/C, 1117 Budapest. E-mail: {\tt dav.foris@gmail.com} and {\tt sipiboti@gmail.com}.}\and
Balázs Maga\thanks{HUN-REN Alfréd Rényi Institute of Mathematics, Reáltanoda utca 13-15, 1053 Budapest. E-mail: {\tt magab@renyi.hu}. Supported by the
NKFIH Grant no. 152535, 
funded by the Ministry of Innovation and Technology of Hungary from the National Research, Development and Innovation Fund.} \and
Botond Örs Sipos{\footnotemark[1]{}}}
\date{}

\begin{document}

\maketitle

\begin{abstract}
    Considering a permutation $\sigma \in S_m$ as a base pattern, a permutation in $S_n$ is called a $\sigma$-discrete interval exchange transformation ($\sigma$-DIET) if it partitions the interval $[n]$ into $m$ subintervals and permutes these blocks according to $\sigma$. For certain choices of $\sigma$, these permutations serve as simplified combinatorial models of genome rearrangement that are widely studied in bioinformatics. The interest in this area is illustrated by the fact that several of these have their own dedicated names, for example, those corresponding to $\sigma=14325$ are called block interchanges.

    We study random compositions of discrete interval exchange transformations with a fixed base pattern $\sigma$. We show that for every non-rotation $\sigma$, if both the length $n$ and the number $k(n)$ of exchanges tend to infinity, the associated random permutons converge in probability to the uniform permuton. Equivalently, the density of every pattern of length $l$ converges in probability to $1/l!$. For sufficiently rapid growth, $k(n)>C_\sigma n^{2m+2}\log n$, we also prove almost-sure convergence. Our proof of convergence in probability combines mixing of the continuous two-point process with a quantitative discretization estimate, while the almost-sure result follows from a separate spectral comparison.

\medskip


\end{abstract}

\section{Introduction}

Interval exchange transformations (abbr. IETs), introduced by Oseledets \cite{Oseledets1966} and first systematically studied by Keane \cite{Keane1975}, form an important family of dynamical systems on the state space $[0, 1]$. Given a permutation of $[m]=\{1, 2, \dots, m\}$, $\sigma\in S_m$ and a positive vector $\mathbf{v}=(v_1, \dots, v_m)$ with $\sum_{i=1}^{m}v_i=1$ the associated IET $T_{\sigma, \mathbf{v}}$ acts by cutting the interval into subintervals according to the lengths given by $\mathbf{v}$ and rearranging them according to $\sigma$. The discrete analogue of the same notion, i.e., cutting and rearranging a discrete interval $[n]$ was introduced in \cite{FerencziZamboni2013} and then studied in a series of subsequent papers under the name of \emph{discrete interval exchange transformation} (abbr. DIET). More specifically, a $\sigma$-DIET is a DIET with $\sigma$ as its underlying permutation.

The importance of DIETs is underlined by the fact that several DIET classes arise naturally in the study of genome rearrangements, where they serve as simplified combinatorial models extensively investigated in the bioinformatics literature. In particular, block interchanges correspond to $14325$-DIETs \cite{CHRISTIE1996165}, block transpositions \cite{BafnaPevzner1998} to $1324$-DIETs, and prefix (resp. suffix) transpositions \cite{LintzmayerFertinDias2017} to $213$-DIETs (resp. $132$-DIETs), provided that intervals of zero length are allowed, as we shall assume throughout.

Motivated by these genome rearrangement operations, we consider the following natural question: what happens if a sequence undergoes repeated rearrangements of a fixed type, with the breakpoints chosen uniformly at random at each step? In particular, does the repeated application of such random rearrangements eventually destroy all large-scale structure in the original ordering? Our main result gives an affirmative answer, with one exceptional family, leading to trivial rearrangements.

Before stating this result, we make the content of previous paragraph more formal: we study random compositions of $\sigma$-DIETs of the same length. Randomness enters through the choice of pieces: we sample $m-1$ separating gaps independently and uniformly at random to divide $[n]$ into $m$ pieces. We refer to the resulting permutation as the uniform random $\sigma$-DIET. (We take note of the fact that the uniform random $\sigma$-DIET is not a uniform random element of a subset of $S_n$, distinct permutations might arise a different number of ways due to zero length pieces.) Let \(\pi_{\sigma,n}^k\) denote the permutation obtained by applying \(k\) independent uniform random \(\sigma\)-DIETs successively to the identity sequence \((1,\ldots,n)\). Thus, \(\pi_{\sigma,n}^k(i)=j\) means that after the rearrangements, the entry \(j\) occupies position \(i\). To help distinguishability, we call IETs on $[0, 1]$ continuous IETs or CIETs. 

We are interested in the asymptotics of $\pi_{\sigma, n}^{k}$ as $n, k\to \infty$. We will formulate our result both elementarily (in terms of quasirandomness, \cite{Cooper2004}) and also within the framework of permutation limits in the sense of \cite{HOPPEN201393}. This limit theory provides a modern point of view on what large permutations look like: the limit objects are identified with probability measures on the unit square with uniform marginals, i.e., \emph{permutons}, extensively studied in the combinatorics literature and drawing independent interest in probability theory and analysis \cite{BASSINO2022108513,BorgaGwynneSun2025PermutonsMeandersLQG,  GLEBOV2015112,  Jasinska2025,Rahman2019}.

There is a class for which the behaviour of $\pi_{\sigma, n}^k$ gets trivial: if $\sigma$ is a \emph{rotation}, i.e., $\sigma(i)\equiv i+a \pmod m$ for every $i$ and some $a$, $\pi_{\sigma, n}^{k}$ will always be a rotation, without achieving any mixing. Our main results establish that for any other $\sigma$ we obtain complete mixing if $n, k\to \infty$ jointly. 

\begin{theorem}\label{thm:main2}
 Let $\sigma\in S_m$ be a non-rotation. If $k(n)\to\infty$ as $n\to \infty$, then
 $$\pi_{\sigma, n}^{k(n)}\xrightarrow{p}\lambda^2.$$
 In other words, the density of every pattern of length $l$ in $\pi_{\sigma, n}^{k(n)}$ tends to $1/l!$ in probability.
\end{theorem}

\begin{figure}[!ht]
    \includegraphics[width=\linewidth]{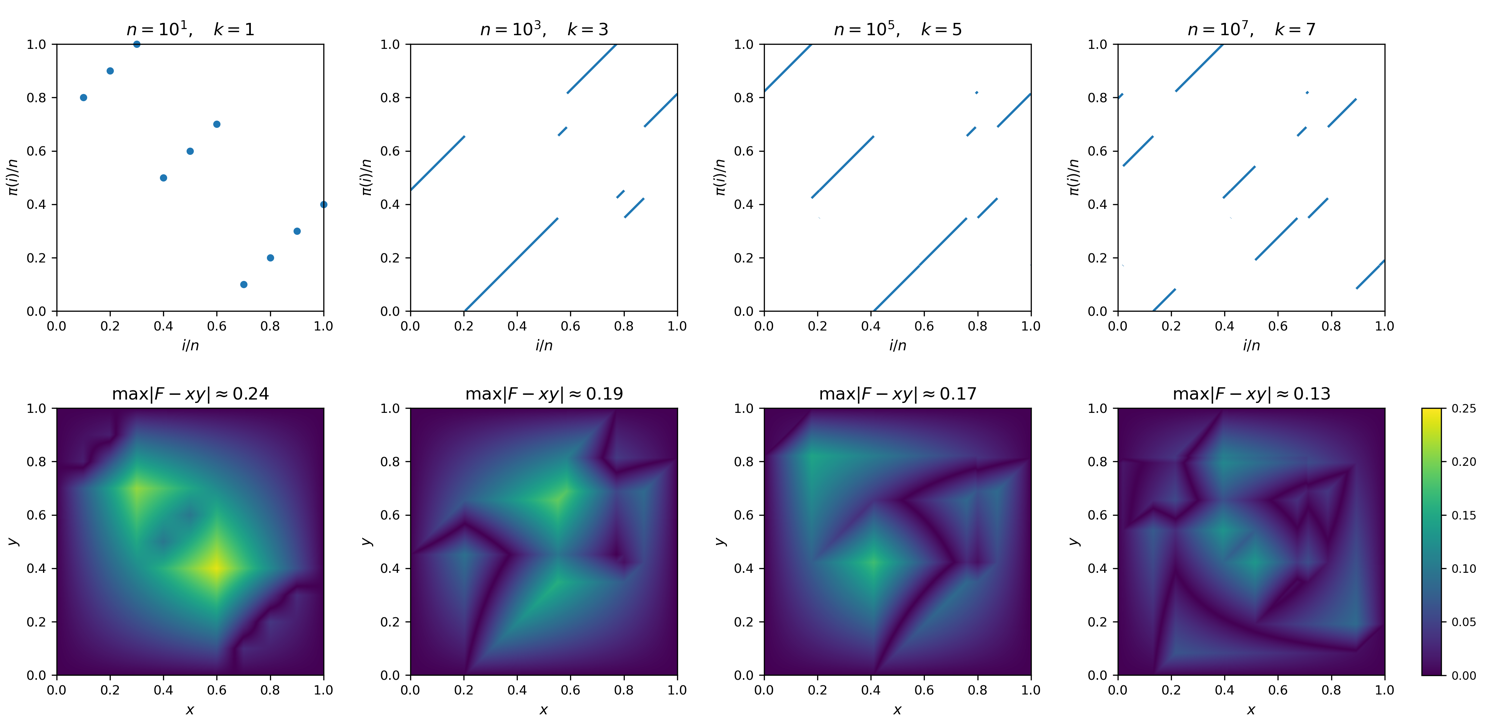}

    \captionsetup{justification=raggedright,
    singlelinecheck=false,
    font=footnotesize}
    \caption{In the first row, $\pi_{321,n}^k$ is visualized for a few choices of $n$ and $k$. Denoting the CDF of the associated permuton by $F$, the heatmaps in the second row display $|F-xy|$, where $xy$ is the CDF of $\lambda^2$. Convergence to $\lambda^2$ in the space of permutons, i.e., weak convergence, is equivalent to $\max|F-xy|$ tending to zero. Although $k$ is only logarithmic in $n$, the selected realizations exhibit a steady decay of this quantity, illustrating \Cref{thm:main2}. Note also that the permutations, consisting of only a few increasing runs, look markedly different from typical uniform random permutations of length $n$, yet this does not preclude proximity to the uniform permuton.} \label{fig:diet}
\end{figure}

The key idea is that for fixed $k$ as $n\to \infty$ we can pass to compositions of random $\sigma$-CIETs of $[0, 1]$, with separators sampled according to $\mathrm{Unif}(0, 1)$. Denote the random piecewise continuous function $[0, 1]\to [0, 1]$ obtained by this composition as $Q_{\sigma}^k$, a random measure-preserving function. Performing this continuous exchange naturally gives rise to a random permuton defined by $\mu_{\sigma}^k = (Q_{\sigma}^k, \mathrm{id})_{\#}(\lambda^1)$, where $\mathrm{id}$ is the identity map of $[0, 1]$. Note that the full mass of this permuton falls on the graph of $(Q_{\sigma}^k)^{-1}$, and intuitively, this is the permuton obtained from the increasing permuton concentrated on the diagonal $\{x=y\}$ by rearranging the pieces according to $Q_{\sigma}^k$.
We find the convergence result concerning the random permuton sequence $\mu_{\sigma}^{k}$ interesting in its own right and formulate it as a separate theorem.

\begin{theorem} \label{thm:ciet_main}
    Let $\sigma\in S_m$ be a non-rotation. Then $\mu_{\sigma}^{k}\to \lambda^2$ in probability.
\end{theorem}

This statement implies \Cref{thm:main2} first for sufficiently slowly growing $k(n)$. A contraction argument then extends the conclusion to every sequence $k(n)\to\infty$: the underlying heuristic is that additional exchanges cannot increase the distance from stationarity.

A spectral argument gives the separate almost-sure result in \Cref{thm:main1}, which is independent of the general convergence-in-probability argument.

\begin{theorem}\label{thm:main1}
 Let $\sigma\in S_m$ be a non-rotation. Then there exist $C_{\sigma}$ such that if $k(n)>C_{\sigma}n^{2m+2}\log n$, then as $n$ goes to infinity,
$$\pi_{\sigma, n}^{k(n)}\xrightarrow{a.s.}\lambda^2.$$
\end{theorem}
\subsection{Related work}

Mixing in the context of CIETs has been studied in numerous papers. \cite{Krotter2012} presents a numerical study for the iteration of some fixed CIETs, in which both the underlying permutation and the cut positions are fixed. In \cite{Yu2016}, this is extended by perturbing the fixed cut positions using random noise, and it is demonstrated numerically that this can accelerate mixing. \cite{Smith2018} provides rigorous results on optimal mixing and also introduces adaptive methods for choosing the cut positions with the aim of speeding up mixing.

We note a close methodological parallel with the work of DeWitt and Dolgopyat \cite{DeWittDolgopyat2026}, who study random compositions of smooth volume-preserving diffeomorphisms of closed Riemannian manifolds. In particular, they show that annealed exponential mixing of the two-point process implies quenched exponential mixing of the one-point dynamics. The underlying mechanism, which is also central to our proof, is to control correlations for typical realizations through their second moments, expressed in terms of the annealed two-point process. This methodological approach was already employed by Dolgopyat, Kaloshin and Koralov \cite{DolgopyatKaloshinKoralov2004} in their study of stochastic flows.

Although our setting and convergence results differ, \Cref{thm:ciet_main} can also be thought of as a quenched statement: $\mu_\sigma^k$ is the random joint distribution of $Q_\sigma^k(X)$ and $X$, where $X\sim \mathrm{Unif}(0,1)$, conditional on the cut positions. As we will see in Section \ref{subs:mixing_statement}, the corresponding annealed two-point process is obtained by following the trajectories of two points subjected to the same random exchanges and averaging over the cut positions.

In \cite{Juschenko2018}, amenability properties of subgroups of the group of all CIETs are studied. Although this work has no immediate connection to ours, we also consider random walks in this group.

\subsection{The organization of the paper}
In \Cref{sec:prelim} we fix notation and recall some tools from the theory of Markov chains. In \Cref{sec:k>>n} we prove \Cref{thm:main1}. In \Cref{sec:k<<n}, we prove \Cref{thm:ciet_main} and use it to prove \Cref{thm:main2}.

\section{Preliminaries} \label{sec:prelim}

\subsection{Basic definitions and notation}

The set of all length $n$ permutations is denoted by $S_n$, while the set of all permutons is denoted by $\Perm$. We denote by $\Id_n$ the identity permutation of length $n$ and put $\Id = \lim \Id_n$, supported by the graph of the identity function $\id$ of $[0, 1]$. The permutation matrix of a permutation $\pi\in S_n$ is denoted by $M_{\pi}$, while the permuton $\widehat{\pi}$ associated with $\pi$ is defined by its Radon--Nikodym derivative with respect to the two-dimensional Lebesgue measure $\lambda^2$:
$$d\widehat{\pi}/d\lambda^2 = n\sum_{j=1}^n{\mathds{1}_{\left[\frac{j-1}{n}, \frac{j}{n}\right]\times\left[\frac{\pi(j)-1}{n},\frac{\pi(j)}{n}\right]}}.$$
 By the fundamentals of permuton theory \cite{HOPPEN201393}, the limit results of \Cref{thm:main2} and \Cref{thm:main1} are equivalent to the alternative formulations with $\pi_{\sigma, n}^k$ being replaced by $\widehat{\pi_{\sigma, n}^k}$, understood in the weak topology of measures. To represent the relationship to $\mu_{\sigma}^k$ symbolically, we use the notation $\mu_{\sigma, n}^k=\widehat{\pi_{\sigma, n}^k}$

To metrize the weak topology on the space of permutons, we use the rectangular distance
$$
d_\square(\mu, \nu)=\sup_{R=[a, b]\times [c, d]}{\big|\mu(R)-\nu(R)\big|}.
$$
We use the total variation distance of measures over various ground spaces, which we denote by $d_{TV}$.

We define CIETs explicitly and their action on permutons.

\begin{definition}\label{action}
    Let $\sigma\in S_m$ and $\mathbf x\in[0,1]^{m-1}$. Write $x_{(1)}\leq\cdots\leq x_{(m-1)}$ for the coordinates of $\mathbf x$ arranged in nondecreasing order, and put $x_{(0)}=0, x_{(m)}=1$. The $\sigma$-CIET $f_{\sigma,\mathbf x}$ is defined by rearranging the intervals $[x_{(i-1)},x_{(i)})$, $i\in[m]$, according to $\sigma$, as follows:

    $$
    f_{\sigma, \bm{x}}(t)=
    \begin{cases}
        t-\sum_{0<j<i}(x_{(j)}-x_{(j-1)})+\sum_{j: \sigma(j)<\sigma(i)}(x_{(j)}-x_{(j-1)}), & t\in [x_{(i-1)},x_{(i)}),\\
        1, & t=1
    \end{cases}
    $$

    This function permutes the half-open intervals of length $(x_{(i)}-x_{(i-1)})$ according to $\sigma$ and leaves $1$ at its place. Coinciding cut positions are allowed and correspond to intervals of zero length.

    Finally, we define $\hat{\sigma}_{\bm{x}}(\nu)$ as the push-forward of $\nu$ by $F_{\sigma, \bm{x}}=(f_{\sigma, \bm{x}}, \id)$.
    
\end{definition}

Visually, $\hat{\sigma}_{\bm{x}}$ transports mass horizontally following $f_{\sigma, \bm{x}}$. The role of endpoints is limited from the measure theoretic point of view, bijectivity statements in the paper are always understood up to null sets.

We refer to the permutations 213, 321, 132 as \emph{elementary permutations}. We will reduce our $\sigma$-DIETs essentially to these permutations, which relies on the following simple lemma

\begin{lemma} \label{lemma:elementary_containment}
    Let \(\sigma\in S_m\) be a non-rotation. Then $\sigma$ must contain an elementary permutation. 
\end{lemma}

\begin{proof}
    We prove by induction on the length of $\sigma$ that if $\sigma$ does not contain an elementary permutation, then it must be a rotation. The base case is trivial for $m=3$.
    
    Suppose that $m>3$ and we know the statement for $m-1$. Consider the pattern $\sigma([m-1])$. This pattern does not contain an elementary permutation, because if it did so, there would be an elementary permutation in $\sigma$. Therefore, it must be a rotation.

    Next, suppose $\sigma(m)<\sigma(m-1)$. There is no $j\in[m]$ such that $\sigma(j)<\sigma(m)<\sigma(m-1)$, because it would be a $132$ pattern, so $\sigma(m)=1$. Furthermore, there is no $j\in[m]$ such that $\sigma(m)<\sigma(m-1)<\sigma(j)$, as this would be a $321$ pattern, so $\sigma(m-1)=m$, which implies that $\sigma$ is a rotation.

    Now suppose $\sigma(m-1)<\sigma(m)$. There is no $j\in[m]$ such that $\sigma(m-1)<\sigma(j)<\sigma(m)$, as it would be a $213$ pattern, so $\sigma(m)=\sigma(m-1)+1$, from which, it follows that $\sigma$ is a rotation.
\end{proof}

\subsection{Prerequisites about Markov chains}

In our study of the $k\gg n$ case, we want to prove that some Markov chains mix sufficiently quickly, to which end we recall a number of spectral tools. When we say that $(P, \pi)$ is a Markov chain, it is understood as $\pi$ is a stationary distribution of $P$. We define $L^2(\pi), L^2_0(\pi)$ as usual, and denote by $P^*$ the adjoint operator of $P$.

The Dirichlet form is a fundamental object in the \(L^2(\pi)\) analysis of reversible Markov chains. It provides a characterization of eigenvalues and hence will prove particularly useful for comparing the convergence rates of chains with the same stationary distribution. In particular, comparisons between Dirichlet forms can provide bounds on their respective spectral gaps. We use the Dirichlet form and path comparison of \cite[Section 2]{DiaconisSaloffCoste1993}.

\begin{definition}[Dirichlet form]
    Let \((P, \pi)\) be a reversible Markov chain on a finite set \(\Omega\). The Dirichlet form for \(f\in L^2(\pi)\) is defined by
    \[
    \mathcal{E}_P(f,f)= \langle f,(I-P)f\rangle_\pi=\frac{1}{2}\sum_{x,y\in \Omega} \pi(x)P(x,y)(f(x)-f(y))^2.
    \]
\end{definition}

Denoting the eigenvalues of $(P, \pi)$ by \(1=\kappa_0(P)\geq\kappa_1(P)\geq...\geq\kappa_{|\Omega|-1}(P)\geq-1\), we have the following description of the spectral gap in terms of the Dirichlet form:

\begin{theorem}[{\cite[Lemma 13.7]{LevinPeres2017}}]\label{dirform-specgap}
    Let (\(P\), \(\pi\)) be a reversible, irreducible Markov chain on the finite set \(\Omega\). Then the spectral gap of \(P\) can be expressed as the infimum of Rayleigh quotients, i.e., 
    \[
    1-\kappa_1=\inf_{\substack{f\in L_0^2(\pi)\\f\not\equiv0}}\frac{\mathcal{E}_P(f,f)}{\|f\|_{2,\pi}^2}
    \]
\end{theorem}

Assume now that $(P,\pi), (P', \pi')$ are reversible, irreducible Markov chains on $\Omega$, with $\pi, \pi'$ having full support. We would like to compare their Dirichlet forms. To this end, we set $E=\{(x, y):P(x,y)>0\}$, and for each $x,y\in \Omega$ with $P'(x,y)>0$ we fix a sequence of states $x=x_0, x_1, \dots, x_j=y$ with each $(x_i, x_{i+1})\in E$. We put $$\Gamma_{x, y}=\{(x_i, x_{i+1}):0\leq i \leq j-1\}.$$
Finally, let
\[
A=\max_{(z,w)\in E} \left\{\frac{1}{\pi(z)P(z,w)}\sum_{\Gamma_{x,y}:(z,w)\in\Gamma_{x,y}}|\Gamma_{x,y}|\pi'(x)P'(x,y)\right\}.
\]
With this notation, the following comparison holds:

\begin{theorem}[{\cite[Theorem 2.1]{DiaconisSaloffCoste1993}}]\label{DSC-comp}
    Let (\(P\), \(\pi\)) and (\(P'\), \(\pi'\)) be reversible, irreducible Markov chains on a finite set \(\Omega\). Then for all \(f\in L^2(\pi)\),
    \[
    \mathcal{E}_{P'}(f,f)\leq A\mathcal{E}_P(f,f).
    \]
\end{theorem}

Combining the previous two theorems, one obtains the following simple spectral gap comparison:

\begin{proposition}\label{specgapcomp}
    Let (\(P\), \(\pi\)) and (\(P'\), \(\pi'\)) be reversible, irreducible Markov chains on a finite set \(\Omega\) with spectral gaps \(1-\kappa_1\) and \(1-\kappa_1'\) respectively. Suppose that \(\pi\equiv\pi'\). Then
    \[
    1-\kappa_1'\leq A(1-\kappa_1)
    \]
\end{proposition}

\begin{proof}
    By \Cref{dirform-specgap} it suffices to compare Rayleigh quotients. From \Cref{DSC-comp} \(\mathcal{E}_{P'}\leq A\mathcal{E}_P\). Dividing by \(\|f\|_{2,\pi}^2=\|f\|_{2,\pi'}^2\) and taking infimum over nonzero \(f\in L_0^2(\pi)=L_0^2(\pi')\) functions, one gets
\[
1-\kappa_{1}'=\inf_{\substack{f\in L_0^2(\pi')\\f\not\equiv0}}\frac{\mathcal{E}_{P'}(f,f)}{\|f\|_{2,\pi'}^2}\leq A\cdot\inf_{\substack{f\in L_0^2(\pi)\\f\not\equiv0}}\frac{\mathcal{E}_P(f,f)}{\|f\|_{2,\pi}^2}=A(1-\kappa_{1})
\]

\end{proof}

The theory developed so far allows us to compare spectral gaps of different Markov chains on \(S_n\). We will use the irreducible Markov chain \(P_{\mathrm{adj}},\pi_{\mathrm{adj}}\) defined by uniformly chosen adjacent swaps as comparison chain: we will construct short paths of interval exchanges resulting in these adjacent swaps. It is straightforward to show that $\pi_{\mathrm{adj}}$ is the uniform distribution as well.

Thus we reduce the problem of determining the spectral gap of $P_{\mathrm{adj}}$. Notice that $P_{\mathrm{adj}}$ is simply the interchange process on the path graph with $n$ nodes. We recall its definition:

\begin{definition}[interchange process] Given a finite graph $G$ with node set $[n]$, edge set $E(G)$ and edge weights $\{c_e\}_{e\in E(G)}$, the continuous-time interchange process is a continuous time Markov chain with state space $S_n$, accounting for $n$ labeled particles populating the vertices of $G$, with a single particle in every node. The transition from a state \(\eta\in S_n\) to a state \(\eta^{xy}\in S_n\) interchanges the particles at vertices \(x\) and \(y\) and occurs at rate \(c_{xy}\).

If the total weight is at most 1, i.e., $\sum_{e\in E(G)} c_{e}\leq 1$, the discrete-time interchange process is defined using the $(c_e)$ parameters as transition probabilities,with the complementary probability being the probability of a lazy step.
\end{definition}

For the spectral gap of interchange processes, we have the following:

\begin{theorem}[{\cite[Theorem~1.1]{CaputoLiggettRichthammer2010}}]\label{aldous}
    For all weighted graphs \(G\) the continuous-time interchange process and the continuous-time random walk have the same spectral gap.
\end{theorem}

We need this statement in discrete time, however, passing to that is just a formality:

\begin{proposition}\label{discretealdous}
    Let $G$ be a weighted graph with total weight at most 1. Then the discrete-time interchange process and the discrete-time random walk have the same spectral gap.
\end{proposition}

\begin{proof}
    Let $P_{\mathrm{ip}}, P_{\mathrm{rw}}$ be the transition matrices of the corresponding discrete-time Markov chains. Poissonize these chains, consider the continuous-time chains with generators 
    $$Q_{\mathrm{ip}}=P_{\mathrm{ip}}-I, \quad Q_{\mathrm{rw}}=P_{\mathrm{rw}}-I$$
    As the respective $Q$ matrices are obtained by just a shift from the respective $P$ matrices, $Q_{\ast}, P_{\ast}$ have the same spectral gap, while by \Cref{aldous}, $Q_{\mathrm{ip}}$ and $Q_{\mathrm{rw}}$ have the same spectral gap.
\end{proof}

\begin{proposition}\label{graphwalk}
    Let \(G\) be the path graph on \(1,...,n\) with each edge \((i,i+1)\) assigned weight \(\frac{1}{n-1}\). The spectral gap of the discrete time random walk on G is
    \[
    \frac{2-2\cos{\frac{\pi}{n}}}{n-1}.
    \]
\end{proposition}

\begin{proof}
    Consider the path graph on \(n\) vertices and let \(P_0\) be the transition matrix of the simple, discrete time random walk on this graph with holding probability \(\frac{1}{2}\) at the endpoints. That is, from each interior vertex the walk moves one step to the left or right with probability \(\frac{1}{2}\) each. At either endpoint, it remains at its current vertex or moves to the only adjacent vertex, each with probability \(\frac{1}{2}\).  By \cite[Example 12.11]{LevinPeres2017}, the eigenvalues of \(P_0\) are \(\cos({\frac{\pi j}{n}})\), \(j=0,1,...,n-1\).  Let \(P\) be the transition matrix of the walk in the theorem. It follows that
    \[
    P=I-\frac{2}{n-1}(I-P_0).
    \]
    Therefore the eigenvalues of \(P\) are
    \[
    1-\frac{2}{n-1}\left(1-\cos\left(\frac{\pi j}{n}\right)\right),
    \]
    consequently, its spectral gap is
    \[
    \frac{2}{n-1}\left(1-\cos\left(\frac{\pi}{n}\right)\right).
    \]
\end{proof}

To estimate the mixing time of $P_\sigma$, we apply the spectral comparison to its multiplicative reversibilisation $P_\sigma^*P_\sigma$ and use the total variation bound of \cite{Fill1991}.
\begin{proposition} \label{multrev_tul}
    Let \(P\) be a Markov chain on the finite set \(\Omega\) with stationary distribution \(\pi\) satisfying \(\pi(x)>0\) for all \(x\in\Omega\). Let \(P^*\) be its adjoint with respect to \(L^2(\pi)\). Then \(P^*P\) is a reversible Markov transition matrix. If \(P^*P\) is irreducible, then \(\pi\) is its unique stationary distribution.
\end{proposition}

\begin{proof}
    The fact that \(P^*P\) is a reversible Markov transition matrix is established in \cite[Section 2.1]{Fill1991}.
    If \(P^*P\) is irreducible, it has a unique stationary distribution. We show that \(\pi\) is stationary for \(P^*P\):
    \[
    \sum_{x\in\Omega} \pi(x)(P^*P)(x,y)=\sum_{x\in\Omega} \sum_{z\in\Omega}\pi(x)P^*(x,z)P(z,y)=\sum_{x\in\Omega}\sum_{z\in\Omega}\pi(z)P(z,x)P(z,y)=\]
\[=\sum_{z\in\Omega}\left(\pi(z)P(z,y)\sum_{x\in\Omega}P(z,x)\right)=\sum_{z\in\Omega}\pi(z)P(z,y)=\pi(y)
    \]
    as \(\pi\) is stationary for \(P\). Thus, \(\pi\) is indeed stationary for \(P^*P\).
\end{proof}

Finally, we present a useful theorem, that bounds the convergence rate of a Markov chain using its multiplicative reversibilisation.
\begin{theorem}[{\cite[Theorem 2.1]{Fill1991}}]\label{tv-multirev}
        Let \(P\) be an irreducible, aperiodic Markov chain on a finite state space \(\Omega\) with stationary distribution \(\pi\). Then for any \(x\in\Omega\)
        \[
        4d_{TV}\left(P^k(x,.),\pi\right)^2\leq (\kappa_1(P^*P))^k\frac{1}{\pi(x)}.
        \]
\end{theorem}

For the continuous two-point process in \Cref{sec:k<<n}, we use the following convergence theorem on a general state space.
\begin{theorem}[{{\cite[Theorem~1]{rosenthal1995review}}}, Asymptotic convergence theorem]\label{thm:asymptcon}
    Suppose that the chain $P(x,A)$ is $\phi$-irreducible, aperiodic, and has a stationary distribution $\pi$. Then for $\pi$ almost every state $x\in S$, we have
    $$
    \lim_{k\rightarrow\infty}d_{TV}\left(P^k(x,.),\pi\right)=0.
    $$
\end{theorem}

\section{Almost sure convergence for $k\gg n$} \label{sec:k>>n}

Let \(P_\sigma\) denote the Markov chain on \(S_n\) generated by uniform random \(\sigma\)-DIETs for a given \(\sigma\in S_m\), and let \(\pi_\sigma\) denote its stationary distribution. (Recall that by a uniform random $\sigma$-DIET, we mean the one with i.i.d. uniform random separator points.) We denote by $P_{\sigma}^*$ its adjoint.

We write $T_{\sigma,(a_1,\ldots,a_m)}$ for the exchange with nonnegative integer block lengths $a_1,\ldots,a_m$ summing to $n$. Below we compose these from left to right.

\begin{proposition}\label{psigma-distr}
      For a non-rotation $\sigma$, the Markov chain \(P_\sigma\) is irreducible and aperiodic. Its unique stationary distribution \(\pi_\sigma\) is the uniform distribution on \(S_n\)
\end{proposition}

\begin{proof}
    The identity permutation is a $\sigma$-DIET, which implies aperiodicity immediately.

    To get irreducibility, note that by \Cref{lemma:elementary_containment}, every non-rotation contains one of $321$, $132$ and $213$. For the first two patterns the following paths 
    swap positions $i$ and $i+1$:
    
    \begin{align*}
    321:\quad&T_{321,(0,i-1,n-i+1)}T_{321,(1,1,n-2)}T_{321,(0,n-i-1,i+1)},\qquad i=1,\ldots,n-1,\\
    132:\quad&T_{132,(0,i+1,n-i-1)}T_{132,(n-2,1,1)}T_{132,(0,n-i-1,i+1)},\qquad i=1,\ldots,n-1.
    \end{align*}
    
    For a pattern occurring in a general $\sigma$, these formulas mean the corresponding $\sigma$-DIETs supported on the three selected indices, 
    which act exactly as the displayed three-block transformations. For $213$, reflect the $132$ paths. 
    Each specified block-length vector has positive probability under the discrete cut model, and adjacent transpositions generate $S_n$. 
    Thus $P_\sigma$ is irreducible.

    It remains to check that the uniform distribution is stationary. To this end, consider the auxiliary deterministic Markov chain in which the $\sigma$-DIET is performed with some deterministically fixed cut positions. The Markov chain we consider is a random mix of these Markov chains, thus it suffices to see that the uniform distribution is stationary for these. But performing $\sigma$ with fixed cut positions accounts for acting with a fixed permutation on the actual state, thus for this Markov chain, the uniform distribution is stationary.
\end{proof}

\Cref{tv-multirev} reduces the mixing estimate to a lower bound on the spectral gap of $P_\sigma^*P_\sigma$.

\begin{theorem}\label{singgap}
    If \(\sigma\in S_m\) is not a rotation, then
    \[
    1-\kappa_1(P_\sigma^*P_\sigma)\geq cn^{-2m-1}
    \]
    for some \(c\in \mathbb{R}_+\) for all sufficiently large \(n\).
\end{theorem}

\begin{proof}
Put $K=P_\sigma^*P_\sigma$ and $h=(n+1)^{-(m-1)}$. We will compare the $K$-chain with the adjacent swap chain, to which end we need to express adjacent swaps as the composition of a few $K$-steps. We have already carried this out in the proof of \Cref{psigma-distr}: we can obtain each adjacent swap by taking holding steps under $P_\sigma^*$ followed by the prescribed exchange under $P_\sigma$. As each prescribed cut vector has probability $h$, including one that gives the identity, each $K$-step in this path has probability at least $h^2$.

Fix a directed edge. For each $i$ and each of the three positions in its path, the initial permutation is uniquely determined by undoing the preceding exchanges from the tail of the edge. Thus the edge occurs at most $3(n-1)$ times. Each path has length at most three, and each directed adjacent swap has stationary flow $1/(n!(n-1))$ as the stationary distribution is uniform. The comparison constant in \Cref{DSC-comp} is therefore at most $9h^{-2}$. Applying \Cref{specgapcomp} and then \Cref{discretealdous,graphwalk} gives
\[
  1-\kappa_1(K)\geq \frac{h^2}{9}
  \frac{2-2\cos(\pi/n)}{n-1}\geq c_\sigma n^{-2m-1}.
\]
\end{proof}

\begin{proof}[Proof of \Cref{thm:main1}]

By \Cref{tv-multirev}, we know
\begin{equation} \label{eq:a.s.conv1}
4d_{TV}\left(P_{\sigma}^k(x,.),\pi_\sigma\right)^2\leq (\kappa_1(P_\sigma^*P_{\sigma}))^{k(n)}\cdot\frac{1}{\pi_\sigma(x)}.
\end{equation}

    From \Cref{singgap} we have 
    \[
    1-\kappa_1(P_\sigma^*P_\sigma)\geq cn^{-2m-1}
    \]
    for some \(c\in \mathbb{R}_+\) for all sufficiently large \(n\). Therefore, the following inequality holds:
    \[
    (\kappa_1(P_\sigma^*P_{\sigma}))^{k(n)}\cdot\frac{1}{\pi_\sigma(x)}\leq (1-cn^{-2m-1})^{C_\sigma n^{2m+2}\log{n}}\cdot n!
    \]
    Let us estimate both factors:
    \[
    (1-cn^{-2m-1})^{C_\sigma n^{2m+2}\log{n}}\leq \exp{(-cn^{-2m-1}\cdot C_\sigma n^{2m+2}\log{n})}=\exp{(
    -c\cdot C_\sigma n\log{n})}
    \]
    \[
    n!\le \exp{(n\log{n}-\frac{1}{2}n)}.
    \]
    Therefore,
    \[
    (\kappa_1(P_\sigma^*P_{\sigma}))^{k(n)}\cdot \frac{1}{\pi_\sigma(x)}\leq \exp{(-c\cdot C_\sigma n\log{n}+n\log{n}-\frac{1}{2}n)}.
    \]
    As $c$ depends only on $\sigma$, we can choose $C_\sigma=1/c$ to get an exponentially decaying sequence, which can be plugged into \eqref{eq:a.s.conv1} to obtain
\begin{equation}\label{eq:a.s.conv2}
d_{TV}\left(P_{\sigma}^k(x,.),\pi_\sigma\right)^2\leq \frac{1}{2}\exp(-n/4).
\end{equation}
By \cite[Lemma~4.2]{HOPPEN201393}, we know that the uniform random permutation $\pi$ of length $n$ is near in probability to $\lambda^2$:
$$\PP(d_\square(\widehat{\pi}, \lambda^2)\geq 16n^{-1/4})\leq \frac{1}{2}\exp(-\sqrt n).$$
We can replace $\pi$ by $\pi_{\sigma, n}^k$ with only a small probability cost due to \eqref{eq:a.s.conv2}:
$$\PP(d_\square(\mu_{\sigma, n}^k, \lambda^2)\geq 16n^{-1/4})\leq \frac{1}{2}\exp(-\sqrt n)+\frac{1}{\sqrt 2}\exp(-n/8).$$
This estimating series is summable, thus almost sure convergence follows from the Borel--Cantelli lemma.
\end{proof}
\begin{remark}

For a non-rotation $\sigma$ with $P_\sigma$ reversible, the comparison in the proof of \Cref{singgap} applies directly to $P_\sigma$. Each path edge now has probability at least $h=(n+1)^{-(m-1)}$, giving $1-\kappa_1(P_\sigma)\geq c_\sigma n^{-m-2}$. Since every state has holding probability at least $h$, $(P_\sigma-hI)/(1-h)$ is a Markov kernel and the smallest eigenvalue of $P_\sigma$ is at least $-1+2h$. The absolute spectral gap is therefore also at least $c_\sigma n^{-m-2}$. Substituting this bound for $P_\sigma^*P_\sigma=P_\sigma^2$ in the proof of \Cref{thm:main1} gives
\[
 k(n)>C_\sigma n^{m+3}\log n
 \quad\Longrightarrow\quad
 \pi_{\sigma,n}^{k(n)}\xrightarrow{a.s.}\lambda^2
\]
for sufficiently large $C_\sigma$.

The emergence of reversibility is not trivial though. As the stationary distribution is uniform, reversibility is equivalent to $P_\sigma  = P_\sigma^*$. As we allow empty intervals in our DIETs, $\sigma=\sigma^{-1}$ is not sufficient for this, we need to compute more carefully that what is the probability that a uniform random $\sigma$-DIET gives rise to specific permutation. This permutation is uniquely determined by the sequence of $m-1$ cut positions. Let the distinct ones be $p_1<\dots<p_{r-1}$, cutting $[n]$ into $r\leq m$ nonempty intervals, $J_1, \dots, J_r$. The key question is the following: for how many distinct choices of the cut position sequence we have that $J_1, \dots, J_r$ are permuted according to $\tau \in S_r$? An occurrence of $\tau$ in $\sigma$ over the index set $I=\{i_1<\dots <i_r\}$ gives rise to (with $i_0=1, i_{r+1}=m$)
$$\frac{(m-1)!}{\prod_{j=1}^{r+1}(i_j-i_{j-1})!}$$
such choices of the cut position sequence: there are $(m-1)!$ ways to sort the $m-1$ cut positions, but the $i_1-1$ smallest cut positions are supposed to be in position zero, the next $i_2-i_1$ ones are in position $p_1$, etc. Coinciding cut positions are exchangeable, giving rise to the denominator. Thus the number of ways a $\sigma$-DIET can permute the nonempty intervals $J_1, \dots, J_r$ according to $\tau$ is
$$C^{J_1, \dots, J_r}_{\tau} =  C_{\tau}=\sum_{I=\{i_1<\dots <i_{r}\}\subseteq [m], \\ \sigma|_I=\tau}\frac{(m-1)!}{\prod_{j=1}^{r+1}(i_j-i_{j-1})!},$$
independent of $J_1, \dots, J_r$.
We obtain the following simple proposition:

\begin{proposition}\label{lemma:reversibility_sufficient_condition}
    If for every $r\leq \min(n,m)$ and every $\tau \in S_r$ we have
$$C_\tau = C_{\tau^{-1}},$$
    then $P_{\sigma}$ is reversible.
\end{proposition}

\begin{example}
    If $\sigma$ is a layered permutation, i.e, there exists $0=i_0<i_1<i_2<\dots <i_r=m$ such that $\sigma$ is decreasing over each interval $(i_s, i_{s+1}]$, and all of them are $\sigma$-invariant, then $\tau$ being a pattern in $\sigma$ implies $\tau=\tau^{-1}$. Thus by \Cref{lemma:reversibility_sufficient_condition}, $P_\sigma$ is reversible for every $n$.
\end{example}
\end{remark}

\section{Convergence in probability through random CIETs} \label{sec:k<<n}

\subsection{Passing from discrete to continuous}

\begin{lemma}\label{lemma:stability}
    Fix $\sigma \in S_m$. There exists $C_m>0$ such that if $\bm{x}, \bm{y} \in [0,1]^{m-1}$ and $A$ is the union of $r$ intervals, then
    $$\lambda \left(f_{\sigma, \bm{x}}(A)\Delta f_{\sigma, \bm{y}}(A)\right)\leq C_mr\|\bm{x}-\bm{y}\|_\infty.$$ 
\end{lemma}

\begin{proof}
    As
    $$\lambda\left (\bigcup_{i=1}^r A_i \Delta \bigcup_{i=1}^r B_i\right) \leq \sum_{i=1}^{r}\lambda(A_i\Delta B_i),$$
    it suffices to consider the case when $A$ is a single interval. 

    Set $\delta=\|\bm{x}-\bm{y}\|_\infty$. Sorting the coordinates cannot increase this distance: each order statistic is $1$-Lipschitz in the supremum norm. Thus we may assume that both cut vectors are increasingly ordered. Setting $x_0=y_0=0$ and $x_m=y_m=1$, the $i$th pieces are defined on $[x_{i-1},x_i)$ and $[y_{i-1},y_i)$. Corresponding endpoints differ by at most $\delta$, so the intervals
    $$A_{\bm{x}, i}=[x_{i-1}, x_i)\cap A, \quad A_{\bm{y}, i}=[y_{i-1}, y_i)\cap A$$
    differ from each other by at most $2\delta$.
    Letting the $i$th pieces be $f_{\bm{x}, i}(t)=t+c$, $f_{\bm{y},i}(t)=t+d$, the constants $c, d$ are linear functions of the cut positions. Thus 
    $$|c-d|=O(m)\cdot \delta.$$
    For translated intervals, the comparison is bounded by the symmetric difference of their domains plus twice the translation displacement:
    $$\lambda\bigl((A_{\bm{x},i}+c)\triangle(A_{\bm{y},i}+d)\bigr)\leq \lambda(A_{\bm{x},i}\triangle A_{\bm{y},i})+2|c-d|.$$
    Since the domains are intersections of intervals whose endpoints differ by at most $\delta$, and $|c-d|=O(m)\delta$, we obtain
    $$\lambda(f_{\bm{x}, i}(A_{\bm{x}, i}) \Delta f_{\bm{y},i}(A_{\bm{y}, i}))=O(m)\cdot \delta.$$
    Taking the contribution of each piece, we obtain the claimed $C_m$, quadratic in $m$.
\end{proof}

\begin{lemma}\label{lemma:stability_iterated}
    Fix $\sigma \in S_m$ and an interval $I\subseteq[0, 1]$. Assume that $\bm{x}_1, \dots, \bm{x}_k, \bm{y}_1, \dots,\bm{y}_k \in [0,1]^{m-1}$ are such that $\|\bm{x}_i-\bm{y}_i\|_\infty\leq\delta$ for some $\delta>0$, $i=1, \dots, k$. Then with
    $$F_k=f_{\sigma, \bm{x}_k}\circ\dots\circ f_{\sigma, \bm{x}_1}, \qquad G_k=f_{\sigma, \bm{y}_k}\circ\dots\circ f_{\sigma, \bm{y}_1},$$
    and with some constant $C_m'$ depending only on $m$, we have
     $$\lambda \left(F_k(I)\Delta G_k(I)\right)\leq C_m'k^2\delta$$
\end{lemma}

\begin{proof}
    Observe that $F_k(I), G_k(I)$ are the unions of at most $1+k(m-1)$ intervals, as every interval exchange introduces at most $m-1$ additional cuts. Thus putting $D_k = \lambda(F_k(I) \Delta G_k(I))$, we get the following recursive bound by \Cref{lemma:stability}:
    $$D_k\leq \lambda \left(f_{\sigma, \bm{y}_k}(F_{k-1}(I))\Delta f_{\sigma, \bm{y}_k}(G_{k-1}(I))\right)+\lambda \left(f_{\sigma, \bm{x}_k}(F_{k-1}(I))\Delta f_{\sigma, \bm{y}_k}(F_{k-1}(I))\right)\leq D_{k-1}+C_m(2+(k-1)(m-1))\delta.$$
    Iterating this down to $D_0=0$, we get a quadratic term in $k$ and hence the claimed bound.
\end{proof}

Recall that the random permuton associated with $\pi_{\sigma, n}^k$ is denoted by $\mu_{\sigma, n}^k$, having constant density in grid cells corresponding to $\pi_{\sigma, n}^k$. For the purposes of the next lemma, we introduce $\widetilde{\mu}_{\sigma, n}^k$ as another permuton associated with $\pi_{\sigma, n}^k$ in which the mass in each of the grid cells is spread uniformly on the increasing diagonal. The $n\to\infty$ asymptotics of $\mu_{\sigma, n}^k$ and $\widetilde{\mu}_{\sigma, n}^k$ is identical, as their rectangular distance is at most $2/n$ for every fixed outcome of $\pi_{\sigma, n}^k$. 
However, $\widetilde{\mu}_{\sigma, n}^k$ can be realized using CIETs which makes them convenient for us now.

\begin{theorem}\label{Wupperbound}
    For a fixed $k$, the sequence of $\mu_{\sigma,n}^k$ converges to $\mu_{\sigma}^k$ in distribution.
\end{theorem}

\begin{proof}
    Using the natural coupling of $\mu_{\sigma, n}^k$ and $\widetilde{\mu}_{\sigma, n}^k$, it suffices to show that $\widetilde{\mu}_{\sigma,n}^k$ converges to $\mu_{\sigma}^k$. We give a natural coupling of these.

    Let $\bm{x}_1, \dots, \bm{x}_k$ be length $m-1$, independent uniform random samples from $(0, 1)$ be the cut positions used to create the random CIET $Q_{\sigma}^k$ for which $\mu_{\sigma}^k=(Q^k_{\sigma}, \id)_\#(\lambda^1)$. Create $\bm{y}_i$ from $\bm{x}_i$ ($i=1, \dots, k$) by putting
    $$\bm{y}_{i, j} = \frac{\lfloor(n+1)\bm{x}_{i, j}\rfloor}{n}, \quad j=1, \dots, m-1.$$
   Note that before normalizing by $n$, each coordinate is uniform in $\{0, 1, \dots, n\}$. Thus for the associated random CIET $Q_{\sigma, n}^k$, we have $\widetilde{\mu}_{\sigma, n}^k=(Q^k_{\sigma, n}, \id)_\#(\lambda^1)$. Note furthermore that the corresponding cut positions $x_{i, j}, y_{i, j}$ differ by at most $1/n$. Applying \Cref{lemma:stability_iterated}, we find that under this coupling, for a rectangle $I\times J$,
   $$|\mu_{\sigma}^k(I\times J) - \widetilde{\mu}_{\sigma, n}^k(I\times J)|=|\lambda(I\cap Q_{\sigma}^k(J)) - \lambda(I\cap Q^k_{\sigma, n}(J))|\leq \lambda(Q^k_{\sigma}(J)\Delta Q^k_{\sigma, n}(J))\leq \frac{C_m'k^2}{n}.$$
    Together with the at most $2/n$ rectangular-distance discrepancy between $\mu_{\sigma,n}^k$ and $\widetilde{\mu}_{\sigma,n}^k$, this proves the quantitative coupling estimate
    $$d_\square(\mu_{\sigma,n}^k,\mu_\sigma^k)\leq \frac{C_m'k^2+2}{n}.$$
    In particular, the bound gives convergence for any $k=k(n)=o(\sqrt n)$ before the general mixing argument is applied, and it yields the claimed fixed-$k$ convergence in distribution.
\end{proof}

\subsection{ \Cref{thm:ciet_main} as a mixing statement}\label{subs:mixing_statement}

Having shown that $\mu_{\sigma,n}^k$ converges in distribution to $\mu_\sigma^k$ for every $k$, we now turn our attention to the convergence of $\mu_\sigma^k$ to $\lambda^2$. Throughout this subsection, we fix $\sigma\in S_m$ and write just $Q^k$ instead of $Q_\sigma^k$. First, we prove the following lemma:

\begin{lemma}  \label{lemma:conv_as_mixing}
    The sequence $d_\square(\mu_\sigma^k,\lambda^2)$ converges to the constant 0 in probability if and only if for every subinterval $I, J \subset [0,1]$ we have
    $$
    \lambda(Q^k(I)\cap J)\xrightarrow{p}\lambda(I)\lambda(J),
    $$
    or equivalently,
    $$
    \lambda(I\cap Q^{-k}(J))\xrightarrow{p}\lambda(I)\lambda(J)
    $$
\end{lemma}
\begin{proof}
    As $Q$ is a measure-preserving bijection for every outcome, the equivalence of the latter two convergence is clear. We will show that the second one of these is equivalent to $d_\square(\mu_{\sigma}^k, \lambda^2)\xrightarrow{p}0$.

    Let $\mathcal{R}$ be the set of all axis-aligned rectangles in $[0, 1]^2$, and let $\mathcal{R}_l$ be the set of all axis-aligned rectangles with vertices in grid points in the $l\times l$ grid of $[0,1]^2$. Then by the definition of rectangular distance and as every permuton has uniform marginals, for arbitrary $l$ we have
    \begin{equation}\label{eq:rect_distance_reformulation1} d_{\square}(\mu_\sigma^k, \lambda^2) = \sup_{R\in \mathcal{R}} |\mu_\sigma^k(R)-\lambda^2(R)|\leq \sup_{R\in \mathcal{R}_l}|\mu_\sigma^k(R)-\lambda^2(R)|+\frac{4}{l},
    \end{equation}
    since any element of $\mathcal{R}$ can be written as the union of a rectangle in $\mathcal{R}_l$ and four strips of width/height at most $1/l$. As $\mu_\sigma^k=(Q^k,\id)_{\#}(\lambda)$, this can be rewritten as
    \begin{equation}\label{eq:rect_distance_reformulation2} d_{\square}(\mu_\sigma^k, \lambda^2) = \sup_{I,J:\ J\times I\in \mathcal{R}} |\lambda(Q^{-k}(J)\cap I)-\lambda(I)\lambda(J)|\leq \sup_{I, J:\ J\times I\in \mathcal{R}_l}|\lambda(Q^{-k}(J)\cap I)-\lambda(I)\lambda(J)|+\frac{4}{l},
        \end{equation}    

    Now by the first identity of \eqref{eq:rect_distance_reformulation2}, we immediately have that  $d_{\square}(\mu_\sigma^k, \lambda^2)\xrightarrow{p}0$ implies $\lambda(Q^{-k}(J)\cap I)\xrightarrow{p}\lambda(I)\lambda(J)$.
    For the other direction, use the inequality of \eqref{eq:rect_distance_reformulation2}: for every $l, \varepsilon>0$ we have
    $$\mathbb{P}(d_\square(\mu_\sigma^k, \lambda^2)>\varepsilon+4/l)\leq \sum_{I,J: I\times J\in\mathcal{R}_l}\mathbb{P}(|\lambda(Q^{-k}(J)\cap I)-\lambda(I)\lambda(J)|>\varepsilon)\to 0,$$
    as each of the finitely many probabilities on the right hand side goes to zero. As this works for every $l, \varepsilon>0$, this proves the convergence of $d_\square(\mu_\sigma^k, \lambda^2)$.

\end{proof}

As a consequence of \Cref{lemma:conv_as_mixing}, it suffices to show that 
$$
\lambda(Q^k(I)\cap J)\xrightarrow{p}\lambda(I)\lambda(J)
$$
which has two components: the convergence of the expectation and the variance:
\begin{align}
    \mathbb E[\lambda(Q^k(I)\cap J)]&\rightarrow\lambda(I)\lambda(J) \label{eq:one_dim_expectation}\\
    \Var (\lambda(Q^k(I)\cap J))&\rightarrow 0\label{eq:variance}
\end{align}
The first one is a one-dimensional question. To understand better the dimensionality of the second, we write it as

$$
\Var(\lambda(Q^k(I)\cap J))=\mathbb E[\lambda(Q^k(I)\cap J)^2]-\mathbb E[\lambda(Q^k(I)\cap J)]^2.
$$
Assuming the convergence of the means, the second term converges to $\lambda(I)^2\lambda(J)^2$, thus the claimed convergence of the variance reduces to
$$
\mathbb E[\lambda(Q^k(I)\cap J)^2]\rightarrow\lambda(I)^2\lambda(J)^2.
$$
After a little more manipulation, such as
$$
\lambda(Q^k(I)\cap J)^2=\lambda^2((Q^k(I)\cap J)\times(Q^k(I)\cap J))=\lambda^2((Q^k(I)\times Q^k(I))\cap(J\times J)),
$$
we arrive at the form
\begin{align}
\mathbb E[\lambda^2((Q^k(I)\times Q^k(I))\cap(J\times J))]\rightarrow\lambda(I)^2\lambda(J)^2.\label{eq:two_dim_expectation}
\end{align}

Thus proving our quenched claim reduces to \eqref{eq:one_dim_expectation} and \eqref{eq:two_dim_expectation}, concerning a one-point and a two-point annealed process, i.e., the ones in which we average over the choice of the cut positions. To ease the discussion, we write up these two processes explicitly.

First, the state space of the one-dimensional process is $(0,1)$ and a transition is given by $Q$, so the transition kernel is
$$
P_{\sigma}^{(1)}(a,H)=\mathbb{P}(Q(a)\in H)=\lambda^{m-1}(\{\bm x\in[0,1]^{m-1}:f_{\sigma,\bm x}(a)\in H\}).
$$
Second, the state space of the two-dimensional process is $S=(0,1)^2\backslash\{(x,y):x=y\}$ and $(Q,Q)$ describes the transitions so that the transition kernel is
$$
P_{\sigma}^{(2)}((a_1,a_2),H)=\mathbb{P}((Q(a_1),Q(a_2))\in H)=\lambda^{m-1}(\{\bm x\in[0,1]^{m-1}:(f_{\sigma,\bm x}(a_1),f_{\sigma,\bm x}(a_2))\in H\}).
$$

Now we can continue the calculation, first, with the one-dimensional statement.

$$
\mathbb E[\lambda(Q^k(I)\cap J)]=\mathbb E[\lambda(\{x\in I:Q^k(x)\in J\})],
$$

because we had
$$
\lambda(Q^{-k}(J)\cap I)=\lambda(J\cap Q^{k}(I)).
$$

Subsequently, we can write
\begin{align*}
    \mathbb E[\lambda(\{x\in I:Q^k(x)\in J\})]&=\int_\Omega\int_I\chi_{\{x:Q_\omega^k(x)\in J\}}d\lambda(x)d\mu(\omega)\\
    &=\int_I\int_\Omega\chi_{\{\omega:Q_\omega^k(x)\in J\}}d\mu(\omega)d\lambda(x)\\
    &=\int_{I\cap(0,1)}\int_\Omega\chi_{\{\omega:Q_\omega^k(x)\in J\cap(0,1)\}}d\mu(\omega)d\lambda(x)\\
    &=\int_{I\cap(0,1)} \left( P_{\sigma}^{(1)}\right)^k(x,J\cap (0,1))d\lambda(x).
\end{align*}
At this point, if we had $\left( P_{\sigma}^{(1)}\right)^k(x,J\cap (0,1))\rightarrow \lambda(J\cap(0,1))$ for almost every $x \in (0,1)$, we could deduce that this integral converges to
$$
\int_{I\cap(0,1)}\lambda(J\cap(0,1))d\lambda(x)=\lambda(I)\lambda(J)
$$
by the dominated convergence theorem.

In the two-dimensional case, we have a similar argument:
\begin{align*}
    \mathbb E[\lambda^2((Q^k(I)\times Q^k(I))\cap(J\times J))]&=\mathbb E[\lambda^2(\{(x,y)\in I\times I:(Q^k, Q^k)(x,y)\in J\times J\})]\\
    &=\int_\Omega\int_{I\times I}\chi_{\{(x,y):(Q_\omega^k, Q_\omega^k)(x,y)\in J\times J\}}d\lambda^2(x,y)d\mu(\omega)\\
    &=\int_{I\times I}\int_\Omega\chi_{\{\omega:(Q_\omega^k, Q_\omega^k)(x,y)\in J\times J\}}d\mu(\omega)d\lambda^2(x,y)\\
    &=\int_{(I\times I)\cap S}\left( P_{\sigma}^{(2)}\right)^k((x,y),(J\times J)\cap S) d\lambda^2(x,y),
\end{align*}
which converges to
$$
\int_{(I\times I)\cap S}\lambda^2((J\times J)\cap S) d\lambda^2(x,y)=\lambda(I)^2\lambda(J)^2
$$
as intended, once the convergence of the integrand is established.
\begin{corollary}\label{cor:thm1.3}
    If $\left(P_{\sigma}^{(1)}\right)^k(x,H)\rightarrow\lambda(H)$ and $\left(P_{\sigma}^{(2)}\right)^k((x,y),H)\rightarrow\lambda^2(H)$ for almost every point in the state spaces, then $\mu_{\sigma}^k\rightarrow\lambda^2$ in probability.
\end{corollary}

\subsection{Convergence for the one-dimensional process}\label{subs:conv1}
In this section, we prove the properties of the one-dimensional Markov process we defined, which together imply $\left(P_{\sigma}^{(1)}\right)^k(a,H)\rightarrow\lambda(H)$ for $\lambda$-almost every $a$ and measurable set $H\subset(0,1)$. While the irreducibility property will also follow from marginalizing the corresponding two-dimensional statement, we find including its proof worthwhile as it extends to all non-identity $\sigma$s, while the two-dimensional statement requires non-rotations.
\begin{lemma}
    If $\sigma$ is not the identity, $P_\sigma^{(1)}$ is $\lambda$-irreducible.
\end{lemma}

\begin{proof}
    The condition $\sigma\neq \Id_m$ implies that there are two distinct indices $i< j$ such that $\sigma(i)>\sigma(j)$. This fact suggests that we should consider the case when the permutation is $21$ first, then, by adding new points, construct such partitions corresponding to the original permutation that are essentially $21$ with partition point $p$ and a small error.

    Let $a\in(0,1)$, $H\subset(0,1)$ with $\lambda(H)>0$ and $b\neq a$ a Lebesgue point of $H$. Observe that we can find a unique $p\in(0,1)\backslash\{a\}$ such that $f_{21,p}(a)=b$. As $p\neq a$, for small enough $r>0$ we have
    $$ p \in \left(\frac{2r}{m}, 1- \frac{2r}{m}\right), \quad 
        a\in \left(\frac{r}{m}, 1- \frac{r}{m}\right), \quad |a-p|>r/m.$$
    As $b$ is a Lebesgue point, for small enough $r>0$ we also have
    $$\lambda(H\cap B(b,r))>(1-\frac{1}{2m})2r.$$
    Fix $r>0$ satisfying all these requirements.

    Now let $\delta=r/m$ and define the following subset of $[0,1]^{m-1}$.

    \begin{align*}
        T=\{\bm x\in [0,1]^{m-1}: x_1&\le x_2\le\dots\le x_{m-1} \text{ and }\\x_l&\in[0,\delta], \text{ if }1\le l\le i-1,\\ x_l&\in[p-\delta,p+\delta], \text{ if } i\le l\le j-1,\\ x_l&\in[1-\delta,1], \text{ if } j\le l\le m-1\}
    \end{align*}
    
     $T$ is a polytope then which contains the cut positions for the original $\sigma$ which "almost" result in $f_{21}$. The vertices of $T$ are certain vectors with all their coordinates in $\{0,\delta, p-\delta,p+\delta,1-\delta,1\}$. The set of vertices will be denoted by $V$.

    Define $f_{\sigma, a}(\bm x)=f_{\sigma,\bm x}(a)$ and let $\bm x \in \operatorname{int}(T)$. This means none of the defining inequalities are saturated, so all coordinates are distinct. Moreover, because of the choice of $\delta$, the coordinates are separated from $a$. If we nudge one of the partition points a little, it does not coincide with any other, and the value $f_{\sigma,a}(\bm x)$ moves left or right a distance equal to that nudge, or stays at its original place. We can conclude that all the partial derivatives of $f_{\sigma,a}$ on $\operatorname{int}(T)$ are identically $-1,0$ or $1$. From this, it follows that

    $$
    f_{\sigma,a}(\bm x)=\gamma+\bm c\cdot\bm x
    $$
    on $\operatorname{int}(T)$, where $\bm c\in\{-1,0,1\}^{m-1}$. Furthermore, this is true on the whole $T$, as $f_{\sigma,a}$ is continuous on the boundary.

    Assume first that $\bm c$ is the null vector. In this case, $f_{\sigma, a}\equiv b$ over $T$, implying $\lambda^{m-1}(f_{\sigma, a}^{-1}(H))\geq \lambda^{m-1}(T)>0$, and we are done.

    Assume now that $\bm c\neq 0$, say $|c_l|=1$.
    From the linearity of $f_{\sigma,a}$, we have that $f_{\sigma,a}(T)=[e,E]$ where $e$ is the minimum and $E$ is the maximum of $f_{\sigma,a}$ on $T$, and each of them is admitted in a vertex of $T$. We claim $|E-e|\geq \delta$. Indeed, take vertices $\bm v, \bm v'$ of $T$, such that they differ only in their $l$th coordinate and each of their coordinates are endpoints of the corresponding permitted intervals in the definition of $T$. As $|c_l|=1$, $|f_{\sigma, a}(\bm v)-f_{\sigma, a}(\bm v')|\geq \delta$ and hence $|E-e|\geq \delta$.

    In addition, $[e,E]\subset B(b,r)$, because starting from the vector in which all coordinates are $0,p$ or $1$, when we move one coordinate to its place, the function value changes by $\delta$ at most, and we had $(m-1)\delta<r$.

    Having shown that $\lambda([e,E])\ge\delta$ and $[e,E]\subset B(b,r)$, we can further deduce to get $\lambda(H\cap [e,E])>0$. Indeed, if we had $\lambda(H\cap[e,E])=0$, then we would have $\lambda(H\cap B(b,r))\le(2r-r/m)$ which is a contradiction.

    To conclude the proof, observe that $\lambda(H\cap[e,E])>0$ implies $\lambda(H\cap(e,E))>0$, and $(e,E)$ happens to be the image of $\operatorname{int}(T)$ under $f_{\sigma,a}$. The measure of the preimage can be bounded by
    $$
    \lambda^{m-1}(f_{\sigma,a}^{-1}(H\cap(e,E)))\ge\frac{1}{\|\bm c\|}\int_{H\cap(e,E)}\lambda^{m-2}(\{\bm x\in T:\gamma+\bm c\cdot\bm x=q\})d\lambda(q).
    $$
    Since $q\in f_{\sigma,a}(\operatorname{int}(T))$, the hyperplane $\gamma+\bm c\cdot\bm x=q$ has a point in $\operatorname{int}(T)$. Therefore, we have $\lambda^{m-2}(\{\bm x\in T:\gamma+\bm c\cdot\bm x=q\})>0$ for every $q\in H\cap(e,E)$. As we integrate over a set of positive measure, we get
    $$
    \lambda^{m-1}(f_{\sigma,a}^{-1}(H))\ge\lambda^{m-1}(f_{\sigma,a}^{-1}(H\cap(e,E)))>0.
    $$
\end{proof}

\begin{proposition}
    For every $\sigma$, $P_\sigma^{(1)}$ is aperiodic. 
\end{proposition}
\begin{proof}
    For $\sigma$ being the identity, this is trivial. In any other case, we can refer to the proof of the previous statement of irreducibility, actually demonstrating the stronger property that $P_\sigma^{(1)}(x, H)>0$ for every $H$ with $\lambda(H)>0$. This rules out any periodic partition of the state space.
\end{proof}
\begin{proposition}
    For every $\sigma$, $\lambda$ is a stationary distribution of $P_\sigma^{(1)}$.
\end{proposition}
\begin{proof}
    We have to check whether
    $$
    \lambda (H)=\int_{(0,1)} P_\sigma^{(1)}(y,H)d\lambda(y)
    $$
    holds for every measurable set $H\subset(0,1)$. According to the definition of the transition kernel, this can be written as a double integral:

    $$
    \int_{(0,1)}\int_{[0,1]^{m-1}}\chi_{\{\bm x:f_{\sigma, \bm x}(y)\in H\}}d\lambda^{m-1}(\bm x)d\lambda(y)
    $$
    Changing the order of the integrals, we get
    $$
    \int_{[0,1]^{m-1}}\int_{(0,1)}\chi_{\{y:f_{\sigma, \bm x}(y)\in H\}}d\lambda(y)d\lambda^{m-1}(\bm x)=\int_{[0,1]^{m-1}}\lambda(H)d\lambda^{m-1}(\bm x)=\lambda(H),
    $$
    because $f_{\sigma,\bm x}$ is a measure preserving bijection.
\end{proof}
The previous three propositions allow us to use \Cref{thm:asymptcon}:

\begin{corollary}\label{cor:1dconv}
    If $\sigma$ is not the identity, for $\lambda$-almost every $a\in(0,1)$, we have
    
    $$
    \lim_{n\rightarrow \infty}d_{TV}\left(\left(P_{\sigma}^{(1)}\right)^n(a, . ),\lambda\right)=0.
    $$

    From this, it follows that for almost every $a\in(0,1)$ and $H\subset(0,1)$ measurable
    $$
    \left(P_{\sigma}^{(1)}\right)^k(a,H)\rightarrow\lambda(H).
    $$
\end{corollary}

\subsection{Convergence for the two-dimensional process}\label{subs:conv2}


\begin{proposition}\label{2dirred}
     Let \(\sigma\in S_m\) be a non-rotation. Then \(P_\sigma^{(2)}\) is \(\lambda^2\)-irreducible and aperiodic.
\end{proposition}

First, we establish the main goal and introduce some notation. Denote \(A=\{(u_1,u_2)\in(0,1)^2:u_1<u_2\}\) and the state space by $S=(0,1)^2\backslash\{(x,y):x=y\}$. To prove irreducibility, we need to prove that for Borel set \(H\subseteq S\) of positive measure, and for every \((x,y)\in S\), there exists a \(k\) such that
\[
\left(P_{\sigma}^{(2)}\right)^k((x,y),H)>0.
\]
By \Cref{lemma:elementary_containment}, $\sigma$ contains an elementary permutation $\tau$. We first give the detailed irreducibility construction for the case $321\in \sigma$; after completing it, we explain how the other two patterns reduce to this case. The constructions use only the three indices of the selected pattern, with the remaining block lengths chosen in a positive-measure set of sufficiently small total length.

Let \(\sigma\in S_m\) and \(1\leq i< j< l\leq m\) be natural numbers such that \(\sigma(i)>\sigma(j)>\sigma(l)\). As before, \(f_{\sigma,\boldsymbol{x}}\) denotes the one dimensional \(\sigma\)-CIET for \(\boldsymbol{x}\in[0,1]^{m-1}\). Let us define its two dimensional version \(T_{\sigma,\boldsymbol{x}}:S\to S\) as 
\[
T_{\sigma,\boldsymbol{x}}(u_1,u_2)=(f_{\sigma,\boldsymbol{x}}(u_1),f_{\sigma,\boldsymbol{x}}(u_2)).
\]
\\
The essential part of the proof is contained in the following claims. The idea is that from any starting point in $A$ we can jump to the proximity of the bottom right corner $(1, 0)$ using a 321-exchange with substantial probability in a controlled way (\Cref{xytocorner}), then by reversing this argument, we can likewise return to any region in $A$ (\Cref{cornertoqr}), and these two observations combine to a $\lambda^2$-irreducibility type bound at least for subsets of $A$ in two steps (\Cref{xytoH}).
\begin{claim}[Probability bound on jumping near the bottom right corner]\label{xytocorner}
Let \((x,y) \in A\) and fix
\[
0<\varepsilon<
\min\left\{
\frac{x}{4},
\frac{y-x}{8},
\frac{1-y}{4}
\right\}.
\]
Let \(R
:=
(1-2\varepsilon, 1-\varepsilon)\times(\varepsilon,2\varepsilon)\) and let \(H\subset R\) be a nonzero-measure Borel set. Then
\[
P_\sigma^{(2)}((x,y),H)\ge c\lambda^2(H)>0
\]
for some \(c\in\mathbb{R_+}\) that depends on \((x,y)\).
\end{claim}

\begin{claim}[Probability bound on jumping back from the bottom right corner]\label{cornertoqr}
Let \((z_1,z_2) \in A\) and fix
\[
0<\varepsilon<
\min\left\{
\frac{z_1}{4},
\frac{z_2-z_1}{8},
\frac{1-z_2}{4}
\right\}.
\]
Let \(R
:=
(1-2\varepsilon, 1-\varepsilon)\times(\varepsilon,2\varepsilon)\). Furthermore, let \(H\subset B_\infty((z_1,z_2),\varepsilon)\) be a nonzero measure Borel set. Then, for all \((x,y)\in R\),
\[
P_\sigma^{(2)}((x,y),H)\ge c\lambda^2(H)>0
\]
for some \(c\in\mathbb{R_+}\) that depends on \((z_1,z_2)\).
\end{claim}

\begin{claim}[To and fro the bottom right corner: a two-step bound]\label{xytoH}
    Let \(0<\varepsilon<\frac{1}{8}\) be arbitrary, and let \((x,y)\in A\), such that \(\varepsilon<\min\left\{x,y-x,1-y\right\}\). Let \(H\subset A\) be a nonzero measure Borel set. Then
    \[
    \left(P_\sigma^{(2)}\right)^2((x,y),H)>c
    \]
    for some \(c\in\mathbb{R}_+\) that depends only on \(\varepsilon\) and \(H\).
\end{claim}

\begin{proof}[Proof of \Cref{xytocorner}]
For notational convenience, in the whole proof of this proposition, we will use \(\boldsymbol{a}\) instead of \(\boldsymbol{x}\). Choose \(0<\varepsilon_1<\frac{\varepsilon}{100}\). It is difficult to handle \(T_{\sigma,\boldsymbol{a}}\) for an arbitrary \(\sigma\), therefore we will rely on \(T_{321,(a,b)}\) to approximate the former. To this end, we will set the \(i\text{-th, } j\text{-th and } l\text{-th}\) intervals long enough to cover most of \((0,1)\), while the rest will have cumulative length at most \(\varepsilon_1\).
The next definition ensures that \(T_{321,(a_i,a_j)}(x,y)\) will be close to the corner \((1,0)\). Let
\[
U
:=
(x+\varepsilon-\varepsilon_1,x+2\varepsilon+\varepsilon_1)
\times
(y-2\varepsilon-\varepsilon_1,y-\varepsilon+\varepsilon_1)
\quad
\text{and} \quad
(a_{i},a_{j})\in U.
\]
Note that thanks to the definition of \(\varepsilon\) and \(\varepsilon_1\) we have
\[
0<x+\varepsilon-\varepsilon_1<x+2\varepsilon+\varepsilon_1<y-2\varepsilon-\varepsilon_1<y-\varepsilon+\varepsilon_1<1.
\]
We define a set \(V\subset[0,1]^{m-3}\) whose elements will determine the lengths of the remaining intervals, or equivalently, they determine the positions of the cutting points relative to \(a_i,a_j\text{ and } a_l\):
\begin{align*}
V:=\{v\in[0,1]^{m-3}:v_1&<v_2<...<v_{m-3},\\
v_p&\in [0,\frac{\varepsilon_1}{m}], \text{ if } 1\le p\le l-3,\\
v_p&\in [1-\frac{\varepsilon_1}{m},1],\text{ if } l-2\le p\le m-3\}.
\end{align*}
As \(V\) has a nonempty interior in \(\mathbb{R}^{m-3}\), \(\lambda^{m-3}(V)>0\). For \(v\in V\) and \((a_i,a_j)\in U\) define \(\boldsymbol{a}_v\in(0,1)^{m-1}\) by
\[
(\boldsymbol{a}_v)_p=
\begin{cases}
v_p, & 1\le p<i,\\
a_i+v_{p-1}, & i<p<j,\\
a_j+v_{p-2}, & j<p<l,\\
v_{p-2}, & l\le p\le m-1\\
a_p, & p\in\{i,j\}
\end{cases}
\]
Introduce the notation \((\boldsymbol{a}_v)_0=0,(\boldsymbol{a}_v)_m=1.\) For simplicity, we will use \(a_i,a_j\) instead of \((\boldsymbol{a}_v)_{i},(\boldsymbol{a}_v)_{j}\). Then
\begin{equation}\label{eps_1_inequ}
(\boldsymbol{a}_v)_{i-1}-(\boldsymbol{a}_v)_0+(\boldsymbol{a}_v)_{j-1}-a_{i}+(\boldsymbol{a}_v)_{l-1}-a_{j}+(\boldsymbol{a}_v)_m-(\boldsymbol{a}_v)_{l}<\varepsilon_1.
\end{equation}
Since \(x<a_{i}<a_{j}<y,\) we have
\begin{equation}\label{321equ}
T_{321,(a_{i},a_{j})}(x,y)
=
\left(
x+1-a_{i},\,
y-a_{j}
\right).
\end{equation}
As \(\varepsilon_1<\frac{\varepsilon}{100}\), we also have
\(
(\boldsymbol{a}_v)_{0}<...<(\boldsymbol{a}_v)_{i-1}<x<a_{i}<(\boldsymbol{a}_v)_{i+1}<...<(\boldsymbol{a}_v)_{l-1}<y<(\boldsymbol{a}_v)_{l}<...<(\boldsymbol{a}_v)_{m}.
\)
The intervals not corresponding to \(i,j,l\) have total length less than \(\varepsilon_1\), by \Cref{eps_1_inequ}. Consequently, their contribution to every coordinate of \(T_{\sigma,\boldsymbol{a}_v}(x,y)\) is bounded by \(\varepsilon_1\) (see \Cref{action}). Hence
\begin{equation}\label{sigmaequ}
T_{\sigma,\boldsymbol{a}_v}(x,y)=(x+1-a_{i}+c_1,y-a_{j}+c_2)
\end{equation}
for some real constants \(|c_1|, |c_2|<\varepsilon_1\), that only depend on \(v\) and do not depend on \(a_i,a_j\).\\
\\
We would like to estimate
\[
P_\sigma^{(2)}((x,y),H)=\mathbb{P}(T_{\sigma,\boldsymbol{a}}(x,y)\in H|(x,y))=\lambda^{m-1}(\{\boldsymbol{a}\in[0,1]^{m-1}:T_{\sigma,\boldsymbol{a}}(x,y)\in H\}).
\]
This motivates introducing the functions \(G_{\sigma}:[0,1]^{m-1}\to S\) and \(G_{\sigma,v}:U\to S\)
as
\[
G_{\sigma}(\boldsymbol{a})=T_{\sigma,\boldsymbol{a}}(x,y)
\quad
\text{and}
\quad
G_{\sigma,v}(a_{i},a_{j})=T_{\sigma,\boldsymbol{a}_v}(x,y)
\]
where \(v\in V\) is fixed in \(G_{\sigma,v}\).\\
\\
As a result of \Cref{321equ} and \Cref{sigmaequ}, we have
\[
\|G_{321}(a_{i}, a_{j})-G_\sigma (\boldsymbol{a}_v)\|_\infty<\varepsilon_1
\]
for all \(v\in V\). From \Cref{sigmaequ} we have \(G_\sigma(\boldsymbol{a}_v)=G_{\sigma,v}(a_i,a_j)\) for any \(v\in V\), therefore
\[
\|G_{321}(a_{i}, a_{j})-G_{\sigma,v} (a_{i},a_{j})\|_\infty<\varepsilon_1.
\]
As in \Cref{321equ}, \(G_{321}(a_i,a_j)=(x+1-a_i,y-a_j)\). As \(G_{321}\) acts coordinate-wise, its image of the rectangle \(U\) is
\[
(1-2\varepsilon-\varepsilon_1,\,
 1-\varepsilon+\varepsilon_1)
\times
(\varepsilon-\varepsilon_1,2\varepsilon+\varepsilon_1)
=
G_{321}\left(U\right).
\]
Since, for every \(v\in V\), \(G_{\sigma,v}\) is a translation of \(G_{321}\) by a vector of \(L^\infty\)-norm less than \(\varepsilon_1\), every point of \(G_{321}(U)\) whose \(L^\infty\)-distance from the boundary of \(G_{321}(U)\) is greater than \(\varepsilon_1\) also belongs to \(G_{\sigma,v}(U)\). Consequently, for all \(v\in V\),
\[
(1-2\varepsilon, 1-\varepsilon)\times(\varepsilon,2\varepsilon)\subset G_{\sigma,v}(U).
\]
Thus, \(H\subset R\subset G_{\sigma,v}(U)\). Since on \(U\), \(G_{\sigma,v}\) is affine and
\(
\left|\det DG_{\sigma,v}\right|=1,
\)
the change-of-variables formula gives
\[
\lambda^2\left(G_{\sigma,v}^{-1}(H)\right)
=
\int_H
\left|
\det DG_{\sigma,v}^{-1}
\right|
\,d\lambda^2
=
\lambda^2(H).
\]
Note that the map \((a_i,a_j)\to\boldsymbol{a}_v\) is affine and preserves the Lebesgue measure. Therefore, as \(\lambda^{m-3}(V)>0\), we have
\begin{align*}
P_\sigma^{(2)}((x,y),H)\geq \lambda^{m-1}(\{\boldsymbol{a}_v:v\in V,(a_i,a_j)\in G_{\sigma,v}^{-1}(H)\})=\\
=\int_V \lambda^2(G_{\sigma,v}^{-1}(H))d\lambda^{m-3}(v)=\int_V\lambda^2(H)d\lambda^{m-3}(v)=\lambda^2(H)\lambda^{m-3}(V)>0.
\end{align*}
This completes the proof of  \Cref{xytocorner}, as \(c=\lambda^{m-3}(V)\) is suitable.
\end{proof}

\begin{proof}[Proof of \Cref{cornertoqr}]
The course of the proof is very similar to that of the previous. Fix \((x,y)\in R\), choose \(0<\varepsilon_1<\frac{\varepsilon}{100}\), and define
\[
U= (y+1-z_2-\varepsilon-\varepsilon_1,y+1-z_2+\varepsilon+\varepsilon_1)\times(x-z_1-\varepsilon-\varepsilon_1,x-z_1+\varepsilon+\varepsilon_1)  \quad \text{and let} \quad (a_i,a_j)\in U.
\]
Note that by the definition of \(\varepsilon\), we have the following inequalities:
\begin{align*}
&0<y<2\varepsilon<1-z_2-2\varepsilon<1-z_2+y-\varepsilon-\varepsilon_1,  \\ &\varepsilon+\varepsilon_1<1-z_2+4\varepsilon<1-z_1-4\varepsilon<x-z_1-\varepsilon-\varepsilon_1,\\
&x-z_1+\varepsilon+\varepsilon_1<x<1.
\end{align*}
Define
\begin{align*}
V:=\{v\in[0,1]^{m-3}:&v_1<v_2<...<v_{m-3}\\
&v_p\in \left[0,\frac{\varepsilon_1}{m}\right], \text{ if } 1\le p\le l-3,\\
&v_p\in \left[1-\frac{\varepsilon_1}{m},1\right],\text{ if } l-2\le p\le m-3\}.
\end{align*}
As before, \(\lambda^{m-3}(V)>0\). For \(v\in V\) and \((a_i,a_j)\in U\) define \(\boldsymbol{a}_v\in(0,1)^{m-1}\) by
\[
(\boldsymbol{a}_v)_p=
\begin{cases}
v_p, & 1\le p<i,\\
a_i+v_{p-1}, & i<p<j,\\
a_j+v_{p-2}, & j<p<l,\\
v_{p-2}, & l\le p\le m-1\\
a_p, & p\in\{i,j\}.
\end{cases}
\]
Introduce again \(G_{\sigma,v}:U\to S\)
as
\[
\quad
G_{\sigma,v}(a_{i},a_{j})=T_{\sigma,\boldsymbol{a}_v}(x,y)
\]
Notice, that with \((\boldsymbol{a}_v)_0=0,(\boldsymbol{a}_v)_m=1\), \Cref{eps_1_inequ} holds. Thus,
\[
T_{\sigma,\boldsymbol{a}_v}(x,y)=(x-a_{j}+d_1,y+1-a_{i}+d_2)
\]
where \(|d_1|,|d_2|<\varepsilon_1\) are constants, that only depend on \(v\). Therefore, short calculations similar to those in the preceding proof give
\[
(z_1-\varepsilon,z_1+\varepsilon)\times(z_2-\varepsilon,z_2+\varepsilon)\subset G_{\sigma,v}(U).
\]
From this point, the calculations are essentially the same as in the proof of \Cref{xytocorner}. So, if \(H\) is a non-null Borel subset of \(B_\infty((z_1,z_2),\varepsilon)\), then
\[
P_\sigma^{(2)}((x,y),H)\ge\lambda^2(H)\lambda^{m-3}(V)>0.
\]
This completes the proof of  \Cref{cornertoqr}, as \(c=\lambda^{m-3}(V)\) is suitable and \(V\) does not depend on \((x,y)\).
\end{proof}

\begin{proof}[Proof of \Cref{xytoH}]
Having completed the main technical part of the proof, it remains to combine the preceding two claims. Let \(X_t\) denote the state of the Markov process at time \(t\). Choose a Lebesgue density point \(w=(w_1,w_2)\in H\) and choose
\[
0<\delta<
\frac{
\min\{
w_1,\,
1-w_2,\,
w_2-w_1,\,
\varepsilon
\}
}{8} \qquad 
\text{and} \qquad
0<\delta_1<\frac{\delta}{100}
\]
Define
\[
R_0
:=
(1-2\delta,1-\delta)
\times
(\delta,2\delta)
\]
and
\begin{align*}
V_0:=\{v\in[0,1]^{m-3}:&v_1<v_2<...<v_{m-3}\\
&v_p\in [0,\frac{\delta_1}{m}], \text{ if } 1\le p\le l-3,\\
&v_p\in [1-\frac{\delta_1}{m},1],\text{ if } l-2\le p\le m-3\}.
\end{align*}
Then
\[
\left(P_\sigma^{(2)}\right)^2((x,y),H)
\ge
\left(P_\sigma^{(2)}\right)^2\bigl((x,y),H\cap B_\infty(w,\delta)\bigr)
\ge
\mathbb{P}\left(
X_1\in R_0,\,
X_2\in H\cap B_\infty(w,\delta)
\,\middle|\,
X_0=(x,y)
\right).
\]
By the Markov property,
\[
\mathbb{P}\left(
X_1\in R_0,\,
X_2\in H\cap B_\infty(w,\delta)
\,\middle|\,
X_0=(x,y)
\right)=
\int_{R_0}
P_\sigma^{(2)}\bigl(z,H\cap B_\infty(w,\delta)\bigr)
\,P_\sigma^{(2)}((x,y),dz).
\]
Applying \Cref{cornertoqr} to \(z\) and \(H\cap B_\infty(w,\delta)\), one has
\[
P_\sigma^{(2)}(z,H\cap B_\infty(w,\delta))\ge \lambda^2(H\cap B_\infty(w,\delta))\lambda^{m-3}(V_0),
\]
thus
\[
\left(P_\sigma^{(2)}\right)^2((x,y),H)
\ge
\int_{R_0}
\,
\lambda^2\bigl(H\cap B_\infty(w,\delta)\bigr)\lambda^{m-3}(V_0)
\,P_\sigma^{(2)}((x,y),dz)=\lambda^2\bigl(H\cap B_\infty(w,\delta)\bigr)\lambda^{m-3}(V_0)
P_\sigma^{(2)}((x,y),R_0).
\]
Apply \Cref{xytocorner} to \((x,y)\) and \(R_0\) to get
\[
P_\sigma^{(2)}((x,y),R_0)\ge \lambda^2(R_0)\lambda^{m-3}(V_0).
\]
Substituting this into the previous expression,
\[
\left(P_\sigma^{(2)}\right)^2((x,y),H)\ge\lambda^2(H\cap B_\infty(w,\delta))\lambda^{m-3}(V_0)\lambda^2(R_0)\lambda^{m-3}(V_0).
\]
Since \(w\) is a Lebesgue density point of \(H\),
\(
\lambda^2\bigl(H\cap B_\infty(w,\delta)\bigr)>0.
\)
As usual, \(\lambda^{m-3}(V_0)>0\), thus the right hand side is greater than \(0\), which concludes the proof of \Cref{xytoH}, as \(c=\lambda^2(H\cap B_\infty(w,\delta))\lambda^{m-3}(V_0)\lambda^2(R_0)\lambda^{m-3}(V_0)\) is suitable.
\end{proof}

\begin{proof}[Proof of \Cref{2dirred}]
Let \((x,y)\in S\) be arbitrary and let \(H\in\mathcal{B}(S)\) be a nonzero measure Borel set. Let \(w=(w_1,w_2)\in H\) be a Lebesgue point of \(H\). Without loss of generality, assume \(w_1<w_2\). Choose
\[
0<\varepsilon<
\frac{
\min\{
w_1,\,
1-w_2,\,
w_2-w_1,\,
x,\,y,\,1-x,\,
1-y,\,
|y-x|
\}
}{8} \qquad 
\text{and} \qquad
0<\varepsilon_1<\frac{\varepsilon}{100}
\]
Then \((H\cap B_\infty(w,\varepsilon))\subset A\). There are two cases: we have already covered the case \(x<y\) in \Cref{xytoH},
so it remains to consider the case \(x>y\). Define the sets \(U\) and \(V\) by
\[
U=\{(u_1,u_2)\in(y+\varepsilon,x-\varepsilon)\times(y+\varepsilon,x-\varepsilon):u_2-u_1>2\varepsilon_1\},
\]
\begin{align*}
V:=\{v\in[0,1]^{m-3}:&v_1<v_2<...<v_{m-3}\\
&v_p\in [0,\frac{\varepsilon_1}{m}], \text{ if } 1\le p\le l-3,\\
&v_p\in [1-\frac{\varepsilon_1}{m},1],\text{ if } l-2\le p\le m-3\}.
\end{align*}
For \(v\in V\) and \((a_i,a_j)\in U\), define \(\boldsymbol{a}_v\in(0,1)^{m-1}\) by
\[
(\boldsymbol{a}_v)_p=
\begin{cases}
v_p, & 1\le p<i,\\
a_i+v_{p-1}, & i<p<j,\\
a_j+v_{p-2}, & j<p<l,\\
v_{p-2}, & l\le p\le m-1\\
a_p, & p\in\{i,j\}.
\end{cases}
\]
Then \(
(\boldsymbol{a}_v)_{0}<...<(\boldsymbol{a}_v)_{i-1}<y<a_{i}<(\boldsymbol{a}_v)_{i+1}<...<(\boldsymbol{a}_v)_{l-1}<x<(\boldsymbol{a}_v)_{l}<...<(\boldsymbol{a}_v)_{m}.
\)
Hence,
\[
T_{\sigma,\boldsymbol{a}_v}(x,y)=(x-a_{j}+d_1,y+1-a_{i}+d_2)
\]
where \(|d_1|,|d_2|<\varepsilon_1\) are constants that only depend on \(v\). Moreover,
\(
x-a_{j}+\varepsilon_1< y+1-a_{i}-\varepsilon_1,
\)
because
\(
a_{i}-a_{j}<0\) and \(x-y<1-2\varepsilon_1\)
from the definitions of \(\varepsilon\) and \(\varepsilon_1\). It is easy to get that
\[
\min\{x-a_j-\varepsilon_1,1-(y+1-a_i+\varepsilon_1),(y+1-a_i-\varepsilon_1)-(x-a_j+\varepsilon_1)\}>\varepsilon-\varepsilon_1.
\]
Let
\[
A_1=\{(u_1,u_2)\in(0,1)^2:u_1<u_2, \min\{u_1,u_2-u_1,1-u_2\}>\varepsilon-\varepsilon_1\}.
\]
Thus \(T_{\sigma,\boldsymbol{a}_v}(x,y)\in A_1\), which allows us to apply \Cref{xytoH} with \(\frac{1}{2}(\varepsilon-\varepsilon_1)\) and \(H\cap B_\infty(w,\varepsilon)\). That means, for every \(z\in A_1\), we have
\[
\left(P_\sigma^{(2)}\right)^2(z,H\cap B_\infty(w,\frac{1}{2}(\varepsilon-\varepsilon_1)))>c>0
\]
for a fixed real \(c\). By the Markov property,
\[
\left(P_\sigma^{(2)}\right)^3((x,y),H)\ge \mathbb{P}(X_1\in A_1, X_3\in (H \cap B_\infty(w,\frac{1}{2}(\varepsilon-\varepsilon_1)))| X_0=(x,y))=\int_{A_1} \left(P_\sigma^{(2)}\right)^2(z,H\cap B_\infty(w,\frac{1}{2}(\varepsilon-\varepsilon_1)))P_\sigma^{(2)}((x,y),dz).
\]
Substitute the previous inequality to get
\[
\left(P_\sigma^{(2)}\right)^3((x,y),H)\ge c\int_{A_1}P_\sigma^{(2)}((x,y),dz)\ge c\mathbb{P}(X_1\in A_1|X_0=(x,y))\ge c\lambda^2(U)\lambda^{m-3}(V)
\]
where the last inequality follows from the fact that for all \(v\in V\) and \((a_i,a_j)\in U\)
\[
T_{\sigma,\boldsymbol{a}_v}(x,y)\in A_1
\]
holds and the map \((v,a_i,a_j)\to \boldsymbol{a}_v\) is a measure preserving affine injection. As usual, \(\lambda^{m-3}(V)>0\), and \(\lambda^2(U)>0\), thus
\[
\left(P_\sigma^{(2)}\right)^3((x,y),H)>0.
\]

We now reduce the remaining elementary patterns to the 321 construction. The identity 
\begin{equation}\label{eq:321_as_two_132}
f_{321,(a,b)}=f_{132,(0,a)}\circ f_{132,(a,b)}\end{equation} allows us to reproduce the \(321\) construction using two \(132\) exchanges. Although the identity involves a boundary point and dependent cut positions, we may perturb the second cut vector independently to \((s,a+u)\), with \(s\) and \(u\) close to zero. On the relevant parameter regions, the resulting two-point map remains affine in \((a,b)\), with a nonvanishing Jacobian. Thus the change-of-variables arguments of Claims \ref{xytocorner}-\ref{cornertoqr} remain valid after restricting to sufficiently small perturbations. The case \(213\) follows by reflection

Let us turn to aperiodicity. Suppose the process has cyclic classes \(A_0\sqcup A_1\sqcup...\sqcup A_{d-1}\), with \(d\ge2\) and each class having positive measure. By our construction, for some $L$ depending on $\sigma$ we have that  $\left(P_{\sigma}^{(2)}\right)^L((x, y), H)$ is positive for every $(x, y)\in A$ and positive-measure Borel set $H\subseteq A$. ($\Cref{xytoH}$ precisely states that if $\sigma$ contains 321, $L=2$ can be chosen, otherwise $L=4$ is sufficient, by \eqref{eq:321_as_two_132}.)  This implies that $A$ is contained by a single cyclic class (up to null-sets), as otherwise the $L$-step chain could reach multiple classes starting from $A$. However, it is immediate that $P_{\sigma}^{(2)}((x, y), A)>0$, since with positive probability all cut locations are below $x$, thus the CIET preserves $x<y$. This is a contradiction, $P_{\sigma}^{(2)}$ is aperiodic indeed.
\end{proof}

\begin{proposition}
    For every \(\sigma\), \(\lambda^2\) is a stationary distribution for \(P_\sigma^{(2)}\).
\end{proposition}

\begin{proof}
    We need to verify
    \[
    \lambda^2(H)=\int_{S} P_\sigma^{(2)}(x,H)d\lambda^2(x)
    \]
    for every measurable set \(H\subset S\). Let
    \[
    G_x=\{\boldsymbol{a}\in (0,1)^{m-1}:T_{\sigma,\boldsymbol{a}}(x)\in H\}.
    \]
    The integral can be rewritten as
    \[
    \int_S \int_{(0,1)^{m-1}} \chi_{G_x}(\boldsymbol{a}) d\lambda^{m-1}(\boldsymbol{a}) d\lambda^2(x).
    \]
    \(T_{\sigma,\boldsymbol{a}}\) is a measure-preserving bijection of \(S\), thus, for every fixed \(\boldsymbol{a}\in(0,1)^{m-1}\),
    \[
    \int_S \chi_{G_x}(\boldsymbol{a}) d\lambda^2(x)=\lambda^2(H).
    \]
    By Fubini's theorem, we can swap the order of integration and apply the preceding equality to get
    \[
    \int_{(0,1)^{m-1}}\int_S \chi_{G_x}(\boldsymbol{a}) d\lambda^2(x) d\lambda^{m-1}(\boldsymbol{a})=\int_{(0,1)^{m-1}} \lambda^2(H) d\lambda^{m-1}(\boldsymbol{a})=\lambda^2(H).
    \]
    Hence \(\lambda^2\) is indeed a stationary distribution for \(P_\sigma^{(2)}\).
\end{proof}

The previous two propositions allow us to use \Cref{thm:asymptcon}:
\begin{corollary}\label{cor:2dconv}
        If \(\sigma\) is a non-rotation, for \(\lambda^2\)-almost every \(z\in S\), we have
    
    \[
    \lim_{k\rightarrow \infty}d_{TV}\left(\left(P_\sigma^{(2)}\right)^k(z, . ),\lambda^2\right)=0.
    \]

    From this, it follows that for almost every \(z\in S\) and \(H\subset S\) measurable
    \[
    \left(P_\sigma^{(2)}\right)^k(z,H)\rightarrow\lambda^2(H).
    \]
\end{corollary}

Now the following is just bookkeeping:

\begin{proof}[Proof of \Cref{thm:ciet_main}]

With \Cref{cor:1dconv} and \Cref{cor:2dconv} in place, \Cref{cor:thm1.3} implies \Cref{thm:ciet_main}.

\end{proof}

\subsection{Getting discrete again}

In what follows we will discretize \Cref{cor:2dconv}. Using the notation of \Cref{Wupperbound}, we will denote by $P_{\sigma, n}$ the Markov operator corresponding to the random CIET $Q^k_{\sigma, n}$. We will use the coupling introduced in that proof.

\begin{lemma} \label{lemma:discretized_mixing}
    Assume that $\sigma$ is a non-rotation. Fix $a, \varepsilon>0$. Then there exists $k_0, n_0$ such that for every $k\geq k_0, n\geq n_0$ and interval $I\subseteq [0, 1]$ with $|I|\geq a$,
    \begin{equation}\label{eq:continuous_two_point_tv}
    d_{TV}((P_{\sigma,n}^{(2)})^k(\nu_I^{\otimes2}), \lambda^2)<\varepsilon,
    \end{equation}
    where $\nu_I$ is the uniform measure on $I$.
\end{lemma}

\begin{proof}
    Put     
    $$b_k =\int d_{TV}\left((P_\sigma^{(2)})^{k}(z, . ),\lambda^2\right)d\lambda^2(z),$$
    by \Cref{cor:2dconv}, $b_k\to 0$.

    Take now an interval $I\subseteq [0, 1]$ with $|I|\geq a$. Then for $g=d\nu_I^{\otimes2}/d\lambda^2$, we have $0\leq g\leq a^{-2}$. Consequently, by the convexity of total variation,
    \begin{equation}\label{eq:discretization}
    d_{TV}((P_{\sigma}^{(2)})^k(\nu_I^{\otimes2}), \lambda^2)\leq a^{-2}b_k.
    \end{equation}

    The two evolved laws are averages, under the coupling of \Cref{Wupperbound}, of the uniform product measures on $Q^k_{\sigma}(I)^2$ and $Q^k_{\sigma,n}(I)^2$. Convexity and the triangle inequality give
    $$d_{TV}((P_{\sigma}^{(2)})^k(\nu_I^{\otimes2}), (P_{\sigma, n}^{(2)})^k(\nu_I^{\otimes2}))\leq \sup d_{TV}(\nu_{Q^k_{\sigma}(I)}^{\otimes2}, \nu_{Q^k_{\sigma,n}(I)}^{\otimes2}),$$
    where the supremum ranges over coupled cut vectors. For sets $A,B$ of equal measure,
    $$d_{TV}(\nu_A^{\otimes2},\nu_B^{\otimes2})=1-\left(\frac{\lambda(A\cap B)}{\lambda(A)}\right)^2\leq\frac{\lambda(A\triangle B)}{\lambda(A)}.$$
    Thus the stability estimate in \Cref{Wupperbound} bounds this distance by $C_m'k^2/(an)$. Applying the triangle inequality with \eqref{eq:discretization}, we obtain
    $$d_{TV}((P_{\sigma,n}^{(2)})^k(\nu_I^{\otimes2}), \lambda^2)\leq a^{-2}b_k+\frac{C_m' k^2}{an}.$$
    Fixing first $k=k_0$ large enough to guarantee the smallness of the first term, we can fix $n_0$ large enough to guarantee the proposed smallness of the full expression. Now the claim extends to arbitrary $k\geq k_0$ due to the stationarity of $\lambda^2$: the total variation distance contracts under additional Markov steps.
\end{proof}

Abusing the notation, denote by $P_{\sigma,n}$ the discrete Markov operator acting on $[n]$ by the random $\sigma$-DIET as well. Lift a probability measure on $[n]^2$ to the density that is constant on each corresponding grid square. This lift preserves total variation, and a rounded CIET permutes whole grid cells, so the lifted discrete kernel agrees exactly with the continuous rounded kernel. Applying the preceding lemma to intervals made of consecutive grid cells gives the following corollary ($\lambda_n$ is the uniform measure on $[n]$):

\begin{corollary}\label{corollary:discretized_mixing}
    Assume that $\sigma$ is a non-rotation. Fix $a,\varepsilon>0$. Then there exist $k_0,n_0$ such that for every $k\geq k_0$, $n\geq n_0$ and interval $I\subseteq[n]$ with $|I|\geq an$,
    \begin{equation}\label{eq:discrete_two_point_tv}
        d_{TV}\left((P_{\sigma,n}^{(2)})^k(\nu_I^{\otimes 2}),\lambda_n^{\otimes 2}\right)<\varepsilon,
    \end{equation}
    where $\nu_I$ is the uniform measure on $I$.
\end{corollary}

Fix now $n$, and let $I,J\subseteq[n]$ be intervals. Let $I^{(n)},J^{(n)}$ denote the corresponding subintervals of $[0,1]$, i.e.,
$$
I^{(n)}=\bigcup_{i\in I}\left[\frac{i-1}{n},\frac{i}{n}\right),
\qquad
J^{(n)}=\bigcup_{j\in J}\left[\frac{j-1}{n},\frac{j}{n}\right).
$$
Let $D_{I,J}^k$ denote the random rectangular discrepancy between $\mu_{\sigma,n}^k$ and $\lambda^2$ on $I^{(n)}\times J^{(n)}$, i.e.,
$$
\begin{aligned}
D_{I,J}^k
&=\mu_{\sigma,n}^k(I^{(n)}\times J^{(n)})
-\frac{|I||J|}{n^2}=\frac1n\#\{i\in I:\pi_{\sigma,n}^k(i)\in J\}
-\frac{|I||J|}{n^2}=\frac1n\#\{j\in J:(\pi_{\sigma,n}^k)^{-1}(j)\in I\}
-\frac{|I||J|}{n^2}.
\end{aligned}
$$

\begin{lemma}\label{lemma:gen_k2}
    Assume that \eqref{eq:discrete_two_point_tv} holds for $k,n,J$. Then for arbitrary $I$ we have
    $$
    \EE[(D_{I,J}^k)^2]<3\varepsilon.
    $$
\end{lemma}

\begin{proof}
    Let $c=|I|/n$ and $d=|J|/n$. Note that $D_{I,J}^k$ involves a sum of indicators, enabling us to compute its second moment. Below, the $\iota$ variables are drawn independently from $\nu_J$. We have
    $$
    \begin{aligned}
    \EE[(D_{I,J}^k)^2]
    &=(cd)^2
    -2cd\cdot\frac1n\sum_{j\in J}
    \PP((\pi_{\sigma,n}^k)^{-1}(j)\in I)+\frac1{n^2}\sum_{j_1,j_2\in J}
    \PP((\pi_{\sigma,n}^k)^{-1}(j_1)\in I,
    (\pi_{\sigma,n}^k)^{-1}(j_2)\in I)\\
    &=(cd)^2
    -2cd^2\PP((\pi_{\sigma,n}^k)^{-1}(\iota)\in I)+d^2\PP\left(
    ((\pi_{\sigma,n}^k)^{-1}(\iota_1),
    (\pi_{\sigma,n}^k)^{-1}(\iota_2))\in I^2
    \right).
    \end{aligned}
    $$

    The first probability here is evaluated under $(P_{\sigma,n}^{(1)})^k(\nu_J)$, and the second under $(P_{\sigma,n}^{(2)})^k(\nu_J^{\otimes 2})$. By the assumed bound, the second law is within $\varepsilon$ in total variation of $\lambda_n^{\otimes 2}$. Marginalization contracts total variation, so the first law is within $\varepsilon$ of $\lambda_n$. Consequently, the probabilities are in $(c-\varepsilon,c+\varepsilon)$ and $(c^2-\varepsilon,c^2+\varepsilon)$, respectively.

    Substituting these bounds, we obtain
    $$
    \begin{aligned}
    \EE[(D_{I,J}^k)^2]
    &<(cd)^2-2cd^2(c-\varepsilon)
    +d^2(c^2+\varepsilon)=(2cd^2+d^2)\varepsilon
    \leq 3\varepsilon,
    \end{aligned}
    $$
    proving the claim.
\end{proof}

\begin{proof}[Proof of \Cref{thm:main2}]
    Fix $q$ and use an $n$-grid whose boundaries are the nearest multiples of $1/n$ to $j/q$, $j=0,\ldots,q$. For all sufficiently large $n$, every grid interval has length at least $1/(2q)$. Apply \Cref{corollary:discretized_mixing} with $a=1/(2q)$ and with $\varepsilon>0$ to be fixed later, obtaining $n_0,k_0$. Then \Cref{lemma:gen_k2} implies that for every grid rectangle $I\times J$ of this grid, once $k\geq k_0$,
    $$\EE [(D_{I, J}^k)^2]<3\varepsilon.$$
    Thus for fixed $I, J$, by Markov's inequality
    $$\PP((D_{I, J}^k)^2\geq \varepsilon^{1/2})\leq3\varepsilon^{1/2},$$
    implying
    $$\PP(\exists I\times J\text{ grid rectangle: }|D_{I, J}^k|\geq \varepsilon^{1/4})\leq 3q^4\varepsilon^{1/2}$$
    by a union bound. An arbitrary rectangle differs from a union of grid rectangles by at most four boundary strips, each of width at most $1/q+1/n$. Since permutons have uniform marginals, we obtain
    $$\PP(d_{\square}(\mu^k_{\sigma, n}, \lambda^2)\geq \varepsilon^{1/4}+4/q+4/n)\leq 3q^4\varepsilon^{1/2}.$$
    Taking $\varepsilon$ to be small enough compared to $q$, this exceptional probability can be arbitrarily small. This holds for every $n\geq n_0$ and $k\geq k_0$, which is valid once $n$ is large enough. This implies the claimed convergence in probability.
    
\end{proof}

\subsection*{AI disclosure}
We used various large language models for generating figures and to get a more comprehensive overview of the related literature. ChatGPT (GPT-6) was used for proofreading the essentially finished manuscript and polishing the text. We take full responsibility for the content of this work.

\printbibliography

@article{BASSINO2022108513,
  title = {Scaling limits of permutation classes with a finite specification: A dichotomy},
  journal = {Advances in Mathematics},
  volume = {405},
  pages = {108513},
  year = {2022},
  issn = {0001-8708},
  doi = {https://doi.org/10.1016/j.aim.2022.108513},
  url = {https://www.sciencedirect.com/science/article/pii/S0001870822003309},
  author = {Frédérique Bassino and Mathilde Bouvel and Valentin Féray and Lucas Gerin and Mickaël Maazoun and Adeline Pierrot},
}

@article{BorgaGwynneSun2025PermutonsMeandersLQG,
  author = {Borga, Jacopo and Gwynne, Ewain and Sun, Xin},
  title = {Permutons, meanders, and {SLE}-decorated {Liouville} quantum gravity},
  journal = {Journal of the European Mathematical Society},
  year = {2025},
  note = {Published online first},
  doi = {10.4171/JEMS/1646},
}

@article{GLEBOV2015112,
  title = {Finitely forcible graphons and permutons},
  journal = {Journal of Combinatorial Theory, Series B},
  volume = {110},
  pages = {112-135},
  year = {2015},
  issn = {0095-8956},
  doi = {https://doi.org/10.1016/j.jctb.2014.07.007},
  url = {https://www.sciencedirect.com/science/article/pii/S0095895614000951},
  author = {Roman Glebov and Andrzej Grzesik and Tereza Klimošová and Daniel Král'},
}

@article{Jasinska2025,
  author = {Jasińska, J. and Ráth, B.},
  title = {Permuton limit of a generalization of the Mallows and k-card-minimum models},
  journal = {Electronic Communications in Probability},
  year = {2025},
  volume = {30},
  doi = {10.1214/25-ECP670},
}

@article{Rahman2019,
  author = {Rahman, M. and Vir{\'a}g, B. and Vizer, M.},
  title = {Geometry of Permutation Limits},
  journal = {Combinatorica},
  year = {2019},
  volume = {39},
  number = {4},
  pages = {933--960},
  doi = {10.1007/s00493-019-3817-6},
  url = {https://doi.org/10.1007/s00493-019-3817-6},
  issn = {1439-6912},
}

@article{HOPPEN201393,
  title = {Limits of permutation sequences},
  journal = {Journal of Combinatorial Theory, Series B},
  volume = {103},
  number = {1},
  pages = {93-113},
  year = {2013},
  issn = {0095-8956},
  doi = {https://doi.org/10.1016/j.jctb.2012.09.003},
  url = {https://www.sciencedirect.com/science/article/pii/S0095895612000706},
  author = {Carlos Hoppen and Yoshiharu Kohayakawa and Carlos Gustavo Moreira and Balázs Ráth and Rudini {Menezes Sampaio}},
}

@article{Oseledets1966,
  author = {Oseledets, V. I.},
  title = {The Spectrum of Ergodic Automorphisms},
  journal = {Soviet Mathematics. Doklady},
  volume = {7},
  year = {1966},
  pages = {776--779},
}

@article{Keane1975,
  author = {Keane, Michael},
  title = {Interval Exchange Transformations},
  journal = {Mathematische Zeitschrift},
  volume = {141},
  number = {1},
  year = {1975},
  pages = {25--31},
  doi = {10.1007/BF01236981},
}

@article{FerencziZamboni2013,
  author = {Ferenczi, S{\'e}bastien and Zamboni, Luca Q.},
  title = {Clustering Words and Interval Exchanges},
  journal = {Journal of Integer Sequences},
  volume = {16},
  number = {2},
  year = {2013},
  pages = {Article 13.2.1},
  note = {9 pages},
}

@article{CHRISTIE1996165,
title = {Sorting permutations by block-interchanges},
journal = {Information Processing Letters},
volume = {60},
number = {4},
pages = {165-169},
year = {1996},
issn = {0020-0190},
doi = {https://doi.org/10.1016/S0020-0190(96)00155-X},
url = {https://www.sciencedirect.com/science/article/pii/S002001909600155X},
author = {David A. Christie}
}

@techreport{rosenthal1995review,
author = {Rosenthal, Jeffrey S.},
title = {A Review of Asymptotic Convergence for General State Space Markov Chains},
institution = {Department of Statistics, University of Toronto},
year = {1995},
number = {Technical Report No. 9502}
}

@article{DiaconisSaloffCoste1993,
author = {Diaconis, Persi and Saloff-Coste, Laurent},
title = {Comparison Theorems for Reversible Markov Chains},
journal = {The Annals of Applied Probability},
volume = {3},
number = {3},
pages = {696--730},
year = {1993},
doi = {10.1214/aoap/1177005359}
}

@book{LevinPeres2017,
  author    = {Levin, David A. and Peres, Yuval},
  title     = {Markov Chains and Mixing Times},
  edition   = {2},
  publisher = {American Mathematical Society},
  year      = {2017},
  series    = {American Mathematical Society},
  volume    = {107},
  doi       = {10.1090/mbk/107}
}

@article{CaputoLiggettRichthammer2010,
author = {Caputo, Pietro and Liggett, Thomas M. and Richthammer, Thomas},
title = {Proof of Aldous' Spectral Gap Conjecture},
journal = {Journal of the American Mathematical Society},
volume = {23},
number = {3},
pages = {831--851},
year = {2010},
doi = {10.1090/S0894-0347-10-00659-4},
eprint = {0906.1238},
archivePrefix = {arXiv}
}

@article{BafnaPevzner1998,
  author  = {Bafna, Vineet and Pevzner, Pavel A.},
  title   = {Sorting by Transpositions},
  journal = {SIAM Journal on Discrete Mathematics},
  volume  = {11},
  number  = {2},
  pages   = {224--240},
  year    = {1998},
  doi     = {10.1137/S089548019528280X}
}

@article{LintzmayerFertinDias2017,
  author  = {Carla Negri Lintzmayer and Guillaume Fertin and Zanoni Dias},
  title   = {Sorting Permutations by Prefix and Suffix Rearrangements},
  journal = {Journal of Bioinformatics and Computational Biology},
  volume  = {15},
  number  = {1},
  pages   = {1750002},
  year    = {2017},
  doi     = {10.1142/S0219720017500020}
}

@article{Cooper2004,
  author = {Cooper, Joshua N.},
  title = {Quasirandom permutations},
  journal = {Journal of Combinatorial Theory, Series A},
  volume = {106},
  number = {1},
  pages = {123--143},
  year = {2004},
  doi = {10.1016/j.jcta.2004.01.006},
}

@article{Fill1991,
  author  = {Fill, James Allen},
  title   = {Eigenvalue Bounds on Convergence to Stationarity
             for Nonreversible Markov Chains, with an
             Application to the Exclusion Process},
  journal = {The Annals of Applied Probability},
  volume  = {1},
  number  = {1},
  pages   = {62--87},
  year    = {1991},
  publisher = {Institute of Mathematical Statistics},
  doi     = {10.1214/aoap/117700598ject}
}

@article{Krotter2012,
  author = {Krotter, Marissa K. and Christov, Ivan C. and Ottino, Julio M. and Lueptow, Richard M.},
  title = {Cutting and Shuffling a Line Segment: Mixing by Interval Exchange Transformations},
  journal = {International Journal of Bifurcation and Chaos},
  volume = {22},
  number = {12},
  pages = {1230041},
  year = {2012},
  doi = {10.1142/S0218127412300418},
}

@article{Yu2016,
  author = {Yu, Mengqi and Umbanhowar, Paul and Ottino, Julio and Lueptow, Richard},
  title = {Cutting and Shuffling of a Line Segment: Effect of Variation in Cut Location},
  journal = {International Journal of Bifurcation and Chaos},
  year = {2016},
  month = {12},
  pages = {1630038},
  volume = {26},
  doi = {10.1142/S021812741630038X},
}

@article{Smith2018,
  author = {Smith, Lauren and Umbanhowar, Paul and Ottino, Julio and Lueptow, Richard},
  title = {Optimized Mixing by Cutting-and-Shuffling},
  journal = {SIAM Journal on Applied Dynamical Systems},
  year = {2018},
  month = {11},
  pages = {2544-2573},
  volume = {17},
  doi = {10.1137/18M1176804},
}

@article{Juschenko2018,
  author    = {Kate Juschenko and Niccol{\`{o}} Matte Bon and Nicolas Monod and Mikael de la Salle},
  title     = {Extensive amenability and an application to interval exchanges},
  journal   = {Ergodic Theory and Dynamical Systems},
  volume    = {38},
  number    = {1},
  pages     = {195--219},
  year      = {2018},
  doi       = {10.1017/etds.2016.32},
  eprint    = {1503.04977},
  archivePrefix = {arXiv},
  primaryClass  = {math.DS}
}

@article{DeWittDolgopyat2026,
  author  = {DeWitt, Jonathan and Dolgopyat, Dmitry},
  title   = {On equivalence of quenched and annealed statistical
             properties for conservative {IID} random dynamical systems},
  journal = {Probability Theory and Related Fields},
  year    = {2026},
  doi     = {10.1007/s00440-026-01531-8},
  url     = {https://doi.org/10.1007/s00440-026-01531-8}
}

@article{DolgopyatKaloshinKoralov2004,
  author  = {Dolgopyat, Dmitry and Kaloshin, Vadim
             and Koralov, Leonid},
  title   = {Sample path properties of the stochastic flows},
  journal = {The Annals of Probability},
  volume  = {32},
  number  = {1A},
  pages   = {1--27},
  year    = {2004},
  doi     = {10.1214/aop/1078415827},
  url     = {https://doi.org/10.1214/aop/1078415827}
}

\end{document}